\documentclass[11pt,a4paper,reqno]{amsart}

\usepackage[T1]{fontenc}
\usepackage{lmodern}
\usepackage{amssymb}

\usepackage{graphicx}
\usepackage[hmargin=30mm,vmargin=28mm]{geometry}
\usepackage{microtype}
\usepackage[hidelinks]{hyperref}
\newtheorem{theorem}{Theorem}
\newtheorem{proposition}{Proposition}
\newtheorem{lemma}{Lemma}
\theoremstyle{remark}
\newtheorem{remark}{Remark}

\title[Geometric Fourier--Galerkin methods for DNLSE]{Geometric Fourier--Galerkin methods for the derivative nonlinear Schr{\"o}dinger equation and convergence analysis under low-regularity assumptions}

\author{Zhao Wang}
\author{Junjie Li}
\author{Chun Li}
\address{School of Mathematics, Nanjing University, Nanjing 210093, China}
\email[Zhao Wang]{652025210020@smail.nju.edu.cn}
\email[Junjie Li]{652023210010@smail.nju.edu.cn}
\email[Chun Li]{lichun@nju.edu.cn}
\thanks{Chun Li is the corresponding author.}

\date{}
\makeatletter
\hypersetup{pdftitle={\@title},pdfauthor={Zhao Wang, Junjie Li, Chun Li}}
\makeatother

\begin{document}

\begin{abstract}
We construct structure-preserving Fourier--Galerkin methods for the derivative nonlinear Schr{\"o}dinger equation on the torus by discretizing its Poisson bracket. Exploiting cancellations in the derivative nonlinearity and using bootstrap and continuation arguments, we establish semi-discrete and fully discrete error estimates under low spatial regularity assumptions. Numerical experiments confirm the predicted convergence rates and exhibit favorable long-time conservation behaviors.
\end{abstract}

\maketitle

\section{Introduction}
\label{sec:introduction}

The derivative nonlinear Schr{\"o}dinger equation (DNLSE) is a fundamental dispersive equation with a derivative-type cubic nonlinearity. In this paper, we consider the Kaup--Newell DNLSE (KN-DNLSE)
\begin{equation}\label{eq:KN-DNLS}
	i u_t + u_{xx} + i (|u|^2u)_x =0,
	\qquad (t,x)\in [0, \infty) \times \mathbb T,
\end{equation}
where \(u=u(t,x)\) is a complex-valued function and \(\mathbb T = \mathbb R/L\mathbb Z\) denotes the one-dimensional torus.
DNLSE was first introduced by Mj{\o}lhus~\cite{mjolhus1976modulational} in the study of nonlinear Alfv\'en waves in magnetized plasmas and has also appeared in nonlinear optics and water-wave theory~\cite{dysthe1979note,moses2007self}. Compared with the classical cubic nonlinear Schr{\"o}dinger equation (NLSE), the derivative in the nonlinearity makes theoretical and numerical analysis more delicate.

Like the classical NLSE, there is a long list of references concerning the well-posedness theory of the DNLSE, we just give a brief introduction below.
On the real line, Hayashi and Ozawa ~\cite{hayashi1992derivative} introduced gauge transformations that convert the derivative-of-product nonlinear term into a more tractable form while preserving the integrability of the system.
Based on this idea and later developments, local well-posedness was established in \(H^s(\mathbb R)\) for \(s\geq 1/2\)~\cite{takaoka1999well}. Global well-posedness was first proved for small data~\cite{colliander2001global,colliander2002refined,wu2015global} and later extended to arbitrary data in the same regularity range~\cite{bahouri2022global}. For \(s<1/2\), ill-posedness in \(H^s(\mathbb R)\) has been established~\cite{biagioni2001ill}. The periodic case is more subtle because the dispersion is weaker. In this setting, Herr~\cite{herr2006cauchy} proved sharp multilinear estimates in Bourgain spaces and obtained local well-posedness in \(H^s(\mathbb T)\) for \(s\geq 1/2\). Under a small mass assumption, global well-posedness was further established for \(s\geq 1\)~\cite{bahouri2024global}. These developments lay a solid foundation of  the study of numerical convergence error analyses under various regularity assumptions.

Numerical methods for nonlinear Schr{\"o}dinger-type equations have been extensively studied from several perspectives, including invariant-preserving methods~\cite{BHL,BUL}, multisymplectic integrators~\cite{Bai1,Bai2,HLL}, finite difference and exponential wave integrators~\cite{Bao1,Bao2}, splitting spectral methods~\cite{Gau}, low-regularity integrators~\cite{CaoLiLin2024,ostermann2018}, and other numerical methods obtained by using various discretization techniques; see~\cite{Barletti2024} for a recent review. Low-regularity integrators aim to establish finite-time temporal convergence and convergence rates under low spatial regularity assumptions. For example, for the $p$-th power NLSE, Ostermann and Schratz~\cite{ostermann2018} proposed a class of exponential-type integrators and established first-order convergence in \(H^r(\mathbb{T}^d)\) for the initial data only required in \(H^{r+1}(\mathbb{T}^d)\) with $r>d/2$, meaning that it only requires the spatial regularity $H^{r+1}$ for the exact solution. It is lower than the \(H^{r+2}\) one required in the classical analysis.

Numerical methods for DNLSE, however, remain comparatively less developed. Existing approaches include finite difference methods for related DNLSE models~\cite{li2017high,li2018numerical}, integrability-based schemes~\cite{he2024partial}, and numerical inverse scattering methods~\cite{cui2024numerical}, while rigorous global error analyses remain relatively limited. \cite{VougiantzisZouraris2026} established optimal second-order discrete \(L^2\) error estimates for a conservative Crank--Nicolson finite difference method with homogeneous Dirichlet boundary conditions. Their analysis assumes sufficient smoothness, including continuous fourth-order spatial derivatives. Recent progress in low-regularity approximation includes the exponential-type integrators of \cite{ji2026low} and the filtered Fourier integrator of \cite{JiLiOstermannZhong2026}. The former work establishes first-order temporal convergence under low spatial regularity assumptions. The latter combines a periodic gauge transformation with a discrete Bourgain-space analysis to obtain convergence estimates for rough solutions. These works advance the connection between the low-regularity local well-posedness theory of KN-DNLSE and its numerical approximation. As usually investigated in the existing works on low-regularity integrators, they did not pay attention to spatial error estimates.
Similar to the NLSE,
\eqref{eq:KN-DNLS} can be reformulated into Hamiltonian system,  is  completely integrable and admits infinitely many conservation laws including mass, momentum, and energy~\cite{hayashi2019long,willox1995complete}.
In principle, the DNLSE serves as an ideal model for the study of structure-preserving algorithms ~\cite{willox1995complete,ma1999inverse}, yet relevant investigations are far fewer than those for the classical NLSE.
\cite{WuYangJiang2026} develop high-order mass-, energy-, and momentum-preserving exponential integrators using an exponential supplementary variable formulation combined with
prediction--correction Lawson Runge--Kutta methods, but no rigorous error analysis is given. Except these cited and discussed here,
we have not found any other works on the structure-preserving algorithms for the DNLSE from the respective of Hamiltonian reformulation.

The exact preservation of selected invariants is valuable in characterizing the long-time dynamics quantitatively.
In this paper, we construct structure-preserving Fourier--Galerkin methods for KN-DNLSE and
give systematic error analysis under low-regularity assumptions. Our contributions are presented in the following two parts.

\begin{enumerate}
	\item \textbf{Structure-preserving numerical methods for KN-DNLSE.}
	We apply Fourier--Galerkin spatial discretization to the Poisson bracket, not to the Hamiltonian reformulation or the original system directly as discussed in existing references ~\cite{BHL,BUL,Bai1,Bai2,HLL,he2024partial,ji2026low,JiLiOstermannZhong2026,willox1995complete,ma1999inverse,WuYangJiang2026},
	yields	a finite-dimensional Hamiltonian system that exactly preserves the Casimir functionals, mass, and momentum. Then applying midpoint and average-vector-field (AVF) methods  to the time leads to the full-discrete schemes preserving mass and the Hamiltonian, respectively; both preserve the Casimir functionals.

	\item \textbf{Analysis of the derivative nonlinearity and low-regularity error estimates.}
	We establish rigorous convergence error estimates, by introducing bootstrap arguments and a special continuous extension strategy together with exploiting the algebraic  cancellation structure in depth, for semi- and full-discretiaztions under low regularity assumptions, which allowing weaker spatial regularity than the smoothness assumptions in \cite{VougiantzisZouraris2026}.

\end{enumerate}

The rest of this paper is organized as follows. Section~\ref{sec:galerkin} introduces the Hamiltonian formulation and the Fourier--Galerkin approximation, including its conservation properties and solvability. Section~\ref{sec:time} presents the midpoint and AVF time discretizations. The error estimates and their proofs are developed in Section~\ref{sec:error}. Section~\ref{sec:numerics} presents numerical experiments on spatial convergence and long-time behavior. We conclude in Section~\ref{sec:conclusion}. The complete tri-Hamiltonian representation is recalled in Appendix~\ref{app:tri-hamiltonian}.

\section{Fourier--Galerkin approximation and Hamiltonian structure}
\label{sec:galerkin}

We construct the semi-discrete system by applying Fourier--Galerkin discretization to the Poisson bracket of KN-DNLSE and restricting the Hamiltonian to the Fourier space. The self-adjointness of the Fourier projection and its commutation with spatial differentiation allow the bracket to retain its Poisson structure in the finite-dimensional space. The resulting Hamiltonian system exactly preserves the Casimir functionals, mass, and momentum. We show that it admits a unique solution for all times and derive its Fourier coordinate form, which provides the basis for the time discretizations and error analysis that follow.

\subsection{Hamiltonian formulation}

The mass, momentum, and energy of KN-DNLSE are given by~\cite{hayashi2019long,willox1995complete}
\begin{align*}
	&M(u)=\int_{\mathbb T}|u|^2\,dx,\qquad
	P(u)
	=
	\int_{\mathbb T}
	\left[
	\frac{i}{2}\bigl(u\bar u_x-\bar u u_x\bigr)
	+\frac12 |u|^4
	\right]dx,\\
	&E(u)
	=
	\int_{\mathbb T}
	\left[
	|u_x|^2
	+
	\frac{3i}{4}|u|^2
	\bigl(u\bar u_x-\bar u u_x\bigr)
	+
	\frac12 |u|^6
	\right]dx.
\end{align*}
Among the Hamiltonian formulations of KN-DNLSE~\cite{willox1995complete,ma1999inverse}, we use the Hamiltonian formulation associated with the momentum. The Hamiltonian operator contains \(\partial_x\), and its compatibility with the Fourier projection is central to the spatial discretization below. The complete tri-Hamiltonian representation is recalled in Appendix~\ref{app:tri-hamiltonian}. We first treat \(q\) and \(r\) as independent complex variables and recover KN-DNLSE under the physical reduction \(q=u\), \(r=\bar u\).

We work in the phase space
\[
X = H^1(%
\mathbb T;\mathbb C)\times H^1(%
\mathbb T;\mathbb C),
\qquad
U=U(t)=(q(t),r(t))^T\in X.
\]
The Hamiltonian operator and functional are
\[
J=
\begin{pmatrix}
	0 & \partial_x\\
	\partial_x & 0
\end{pmatrix}
\quad \text{and} \quad
H=\int_{\mathbb{T}}
\left[
-\frac{i}{2}(q r_x-q_x r)
-\frac12 q^2r^2
\right]dx,
\]
with the associated Poisson bracket
\begin{equation*}
	\{F,G\}(U)
	=
	\int_{\mathbb T}
	\left[
	\frac{\delta F}{\delta q} %
	\,\partial_x\left(\frac{\delta G}{\delta r}\right)
	+
	\frac{\delta F}{\delta r}%
	\,\partial_x\left(\frac{\delta G}{\delta q}\right)
	\right]dx
\end{equation*}
for sufficiently smooth functionals \(F,G:X\to\mathbb C\).
For preliminaries on Poisson brackets and Hamiltonian structures, we refer to \cite{poisson}. Thus we obtain the following Hamiltonian reformulation of KN-DNLSE:
\begin{equation*}
	U_t=\{U,H\}=J\frac{\delta H}{\delta U}.
\end{equation*}
The nontrivial kernel of \(J\) gives rise to Casimir functionals~\cite{MarsdenRatiu1999}. In particular,
\begin{equation*}
	C_1(U)=\int_{\mathbb T} q\,dx,
	\qquad
	C_2(U)=\int_{\mathbb T} r\,dx
\end{equation*}
are Casimirs associated with \(J\), since their variational gradients belong to \(\ker J\).

\subsection{Fourier--Galerkin approximation}

We use the following variational form of \eqref{eq:KN-DNLS}: find \(u:[0,T]\to H^1(\mathbb T)\) such that
\begin{equation}\label{weak-1}
	\langle u_t,v\rangle
	=
	-\langle iu_x-|u|^2u,\; v_x\rangle,
	\qquad \forall\, v\in H^1(\mathbb T),
\end{equation}
where $\langle \cdot,\cdot \rangle$ is the standard \(L^2(\mathbb T)\) inner product given by
\[
\langle f,g\rangle=\int_{\mathbb T} f(x) \overline{g(x)}
\,dx.
\]
Define
\[
V_N:=\mathrm{span}\{e^{i\mu_k x}: |k|\le K\},
\qquad N=2K+1,
\]
where \(\mu_k=2\pi k/L\). Throughout this paper, unless otherwise specified, \(V_N\) is equipped with the standard \(L^2\)-norm.
The Fourier projection operator \(\Pi_N:L^2(\mathbb T)\to V_N\) is given by
\[
\Pi_N f=\sum_{|k|\le K}\widehat f_k\,e^{i\mu_k x},
\qquad
\widehat f_k=\frac1L\int_{\mathbb T} f(x)e^{-i\mu_k x}\,dx.
\]
The projection operator has several basic properties.

\begin{proposition}[Properties of Fourier projection~\cite{shenjie}]
	\label{prop-projection}
	The Fourier projection operator \(\Pi_N\) satisfies:
	\begin{enumerate}
		\item \textbf{Commutation with derivative:}
		\[
		\Pi_N\partial_x=\partial_x\Pi_N.
		\]

		\item \textbf{Orthogonality:} \(\Pi_N f\) is the unique element in \(V_N\) such that
		\[
		\langle \Pi_N f-f,v_N\rangle=0,
		\qquad \forall\, v_N\in V_N.
		\]

		\item \textbf{Approximation estimate:} if \(f\in H^m(\mathbb T)\), then for \(0\le s\le m\),
		\[
		\|f-\Pi_N f\|_{H^s(\mathbb T)}
		\le C_1(1+K^2)^{\frac{s-m}{2}}\|f\|_{H^m(\mathbb T)}.
		\]
		Equivalently,
		\[
		\|f-\Pi_N f\|_{H^s(\mathbb T)}
		\le C_2 N^{\,s-m}\|f\|_{H^m(\mathbb T)}.
		\]
	\end{enumerate}
\end{proposition}

The approximation problem is given as follows: find
\[
u_N:[0,T]\to V_N
\]
such that
\begin{equation*}
	\langle (u_N)_t,v_N\rangle
	=
	-\langle i (u_N)_x-|u_N|^2u_N,\;(v_N)_x\rangle,
	\qquad \forall v_N\in V_N.
\end{equation*}
Since each function in the finite-dimensional space \(V_N\) is smooth, the above variational form can be rewritten by integration by parts as
\begin{equation*}
	\left\langle
	(u_N)_t-\partial_x\bigl(i (u_N)_x-(|u_N|^2u_N)\bigr),
	v_N
	\right\rangle
	=0,
	\qquad \forall v_N\in V_N.
\end{equation*}
Owing to the orthogonality of \(\Pi_N\), this is equivalent to
\begin{equation*}
	(u_N)_t
	=
	\Pi_N\partial_x\bigl(i (u_N)_x-(|u_N|^2u_N)\bigr).
\end{equation*}
By virtue of the commutation relation \(\Pi_N\partial_x=\partial_x\Pi_N\), we further obtain
\begin{equation}\label{eq:projected-strong-2}
	(u_N)_t
	=
	\partial_x\Bigl(i (u_N)_x-\Pi_N(|u_N|^2u_N)\Bigr).
\end{equation}

We now describe the Galerkin discretization of the Poisson bracket underlying this approximation.
Denote the phase space by
\(
X_N:=V_N\times V_N.
\)
Setting \(U_N=(q_N,r_N)^T\in X_N\), the semi-discrete system reads
\begin{equation}\label{eq:two-component-galerkin}
	\left\{
	\begin{aligned}
		(q_N)_t&=\partial_x\Bigl(i(q_N)_x-\Pi_N(q_N^2r_N)\Bigr),\\
		(r_N)_t&=\partial_x\Bigl(-i(r_N)_x-\Pi_N(q_Nr_N^2)\Bigr).
	\end{aligned}
	\right.
\end{equation}
Under the physical reduction \(q_N = u_N, r_N=\overline{u_N}\), this reduces to \eqref{eq:projected-strong-2}.
For sufficiently smooth functionals \(F,G:X_N\to\mathbb C\).
and \(V_N=(\varphi_N,\psi_N)\in X_N\), we define the finite-dimensional
\(L^2\)-gradient
\[
\frac{\tilde\delta F}{\tilde\delta U_N}
=
\left(
\frac{\tilde\delta F}{\tilde\delta q_N},
\frac{\tilde\delta F}{\tilde\delta r_N}
\right)
=
\left(
\Pi_N\!\left(\frac{\delta F}{\delta q_N}\right),
\Pi_N\!\left(\frac{\delta F}{\delta r_N}\right)
\right)
\in X_N
\]
by the identity
\[
DF(U_N)[V_N]
=
\int_{\mathbb T}
\left(
\frac{\tilde\delta F}{\tilde\delta q_N}\,\varphi_N
+
\frac{\tilde\delta F}{\tilde\delta r_N}\,\psi_N
\right)\,dx.
\]
We further defines the discrete Poisson bracket
\begin{equation}\label{Poisson-semi}
	\{F,G\}_N(U_N)
	=
	\int_{\mathbb T}\left[
	\frac{\tilde\delta F}{\tilde\delta q_N}
	\,\partial_x\left(\frac{\tilde\delta G}{\tilde\delta r_N}\right)
	+
	\frac{\tilde\delta F}{\tilde\delta r_N}
	\,\partial_x\left(\frac{\tilde\delta G}{\tilde\delta q_N}\right)
	\right] \,dx.
\end{equation}
More precisely, extend \(F,G\) to the continuous phase space by \(F^\sharp(U)=F(\Pi_N U)\) and \(G^\sharp(U)=G(\Pi_N U)\), where \(\Pi_N\) acts componentwise. The self-adjointness of \(\Pi_N\) and the identity \(\Pi_N\partial_x=\partial_x\Pi_N\) give
\begin{align}\label{eq:galerkin-bracket}
	\{F,G\}_N(U_N)
	&=
	\{F^\sharp,G^\sharp\}(U_N).
\end{align}
Thus \eqref{Poisson-semi} is the Galerkin discretization of the continuous Poisson bracket. Its constant skew-adjoint structure operator ensures skew-symmetry and the Jacobi identity. The semi-discrete dynamics are then generated by this bracket and the restricted Hamiltonian. Below we suppress the tilde and write the finite-dimensional gradient as \(\delta F/\delta U_N\).
Define the semi-discrete Hamiltonian
\begin{equation*}
	H(U_N)
	:=
	\int_{\mathbb T}
	\left[
	-\frac{i}{2}\bigl(q_N(r_N)_x-(q_N)_x r_N\bigr)
	-\frac12 q_N^2r_N^2
	\right]dx.
\end{equation*}
It is immediately verified that its variational derivative is
\begin{equation*}
	\frac{\delta H}{\delta U_N}
	=
	\begin{pmatrix}
		-i(r_N)_x-\Pi_N(q_Nr_N^2)\\[1mm]
		i(q_N)_x-\Pi_N(q_N^2r_N)
	\end{pmatrix}
\end{equation*}
so that the Hamiltonian system
\begin{equation*}
	(U_N)_t
	=
	J\frac{\delta H}{\delta U_N},
\end{equation*}
coincides with \eqref{eq:two-component-galerkin}.

The restriction of \(J\) to \(X_N\) retains the Casimir structure of the
continuous Poisson bracket. Define the semi-discrete mass and momentum by
restricting their continuous counterparts to \(X_N\):
\[
M(U_N)=\int_{\mathbb T} q_N r_N\,dx,
\]
and
\[
P(U_N)
=
\int_{\mathbb T}
\left[
\frac{i}{2}\bigl(q_N(r_N)_x-r_N(q_N)_x\bigr)
+\frac12 q_N^2r_N^2
\right]\,dx
=
-H(U_N).
\]

Moreover, \(X_N\) is invariant under spatial translations, and the
semi-discrete Hamiltonian is translation invariant. Hence the translation symmetry is retained exactly by the Fourier--Galerkin discretization. By Noether's theorem, the corresponding conservation law is naturally inherited. In the present problem, this conserved quantity is the mass \(M\).

\begin{theorem}\label{thm:semi-con}
	The semi-discrete system \eqref{eq:two-component-galerkin} preserves the
	Casimir functionals \(C_1(U_N)\) and \(C_2(U_N)\), the mass \(M(U_N)\), and
	the momentum \(P(U_N)\).
\end{theorem}

Under the physical reduction \(q_N=u_N\), \(r_N=\overline{u_N}\), these functionals become
\[
M(u_N)=\int_{\mathbb T}|u_N|^2\,dx,
\]
and
\begin{equation*}
	P(u_N)
	=
	\int_{\mathbb T}
	\left[
	\frac{i}{2}\bigl(u_N(\overline{u_N})_x-\overline{u_N}(u_N)_x\bigr)
	+\frac12 |u_N|^4
	\right]dx.
\end{equation*}

\subsection{Fourier representation and solvability}

For numerical implementation, we rewrite the semi-discrete system in Fourier coordinates. Let
\begin{equation*}
	\begin{aligned}
		q_N(x,t)&=\sum_{|k|\le K}q_k(t)e^{i\mu_kx},
		\qquad
		r_N(x,t)&=\sum_{|k|\le K}r_k(t)e^{i\mu_kx}.
	\end{aligned}
\end{equation*}
In terms of Fourier coefficients, the semi-discrete Hamiltonian takes the form
\begin{equation*}
	H
	=
	-\,L\sum_{|k|\le K}\mu_k\,q_k r_{-k}
	-\frac{L}{2}
	\sum_{\substack{|k_j|\le K\\ k_1+k_2+k_3+k_4=0}}
	q_{k_1}q_{k_2}r_{k_3}r_{k_4}.
\end{equation*}
The factor \(L\) is the length of \(\mathbb T\).
The corresponding finite-dimensional Hamiltonian system is
\[
\dot q_k=\frac{i\mu_k}{L}\frac{\partial H}{\partial r_{-k}},
\qquad
\dot r_k=\frac{i\mu_k}{L}\frac{\partial H}{\partial q_{-k}},
\qquad |k|\le K.
\]
By direct differentiation, under the physical reduction \(q_N=u_N\), \(r_N=\overline{u_N}\), the system becomes
\begin{equation}\label{semi}
	\dot u_k
	=
	-\,i\mu_k^2 u_k
	-
	i\mu_k
	\sum\limits_{\substack{k_1-k_2+k_3=k\\ |k_j|\le K}}
	u_{k_1}\overline{u_{k_2}}u_{k_3}.
\end{equation}

For each fixed \(N\), the polynomial system \eqref{semi} has a unique local solution for every initial value in \(V_N\). Conservation of the mass \(M(u_N)=L\sum_{|k|\le K}|u_k(t)|^2\) keeps the coefficient vector bounded. The standard continuation theorem for ODEs therefore extends the solution to all times.

\begin{proposition}\label{semi-GWP}
	For any \(N\in\mathbb Z^+\) and \(u_N(0)\in V_N\), equation~\eqref{semi} has a unique global solution.
\end{proposition}

\section{Structure-preserving time discretizations}
\label{sec:time}

We apply the implicit midpoint and AVF integrators to obtain two symmetric, structure-preserving fully-discrete methods for KN-DNLSE. Let \(\tau\) be the time step, let \(y^n\) denote the numerical solution at \(t=n\tau\), and set \(y^{n+\xi}=(1-\xi)y^n+\xi y^{n+1}\). In particular, \(y^{n+1/2}=(y^n+y^{n+1})/2\).

Consider a system of ODEs
\[
\dot y = f(y).
\]
The implicit midpoint method reads
\[
\frac{y^{n+1} - y^n}{\tau} = f(y^{n+1/2}),\qquad n = 0, 1, 2, \dots.
\]
Applying this to \eqref{semi}, we obtain
\begin{align}\label{midpoint}
	\frac{u_k^{n+1} - u_k^n}{\tau}
	=
	-\,i\mu_k^2 u_k^{n+1/2}
	-
	i\mu_k
	\sum_{\substack{k_1-k_2+k_3=k\\ |k_j|\le K}}
	u_{k_1}^{n+1/2}\overline{u_{k_2}^{n+1/2}}u_{k_3}^{n+1/2}.
\end{align}
This scheme is denoted by Scheme-Mid.

The AVF method is given by
\[
\frac{y^{n+1} - y^n}{\tau} = \int_0^1 f(y^{n+\xi}) \,d\xi,\qquad n = 0, 1, 2, \dots.
\]
Applied to \eqref{semi}, it yields
\begin{align}\label{AVF}
	\frac{u_k^{n+1} - u_k^n}{\tau}
	=
	\int_0^1 \left[ -i\mu_k^2 u_k^{n+\xi}
	- i\mu_k
	\sum_{\substack{k_1-k_2+k_3=k\\ |k_j|\le K}}
	u_{k_1}^{n+\xi}\overline{u_{k_2}^{n+\xi}}u_{k_3}^{n+\xi}\right] \,d\xi.
\end{align}
Since the integrand in \eqref{AVF} is polynomial, the integral can be calculated analytically. This scheme is denoted by Scheme-AVF. For either method, the fully-discrete solution at \(t_n=n\tau\) is denoted by \(U_N^n\), which can be represented either by the coefficient vector
$$ U_N^n=(u_{-K}^n,u_{-K+1}^n,\ldots, u_{K}^n)^T $$
or by its Fourier reconstruction
$$ U_N^n(x)=  \sum\limits_{|k|\leq K} u_k^n e^{i\mu_k x}. $$

Under the physical reduction, the two complex-conjugate Casimirs are represented by the zero Fourier mode:
\begin{equation*}
	C_1(U_N^n)=Lu_0^n,
	\qquad
	C_2(U_N^n)=L\overline{u_0^n}.
\end{equation*}
The mass and momentum are
\begin{equation*}
	M(U_N^n) = L\sum_{|k|\le K} |u_k^n|^2,
\end{equation*}
\begin{equation*}
	P(U_N^n) =
	\,L\sum_{|k|\le K}\mu_k\,|u_k^n|^2
	+\frac{L}{2}
	\sum_{\substack{|k_j|\le K\\ k_1+k_2-k_3-k_4=0}}
	u_{k_1}^n u_{k_2}^n \overline{u_{k_3}^n}\overline{u_{k_4}^n}.
\end{equation*}

Direct calculations give the following fully-discrete conservation properties.
\begin{theorem}\label{thm-full-con}
	The midpoint scheme preserves the mass, i.e., \(M(U_N^n)=M(U_N^0)\). The AVF scheme preserves the momentum, i.e., \(P(U_N^n)=P(U_N^0)\). Both methods preserve the Casimir functionals,
	\[ C_1(U_N^n)= C_1(U_N^0)\qquad {\rm and }\qquad C_2(U_N^n)= C_2(U_N^0). \]
\end{theorem}

\section{Error estimates under low regularity}
\label{sec:error}

We first establish the semi-discrete error bound by combining a nonlinear stability estimate with a bootstrap argument. We then apply the same cancellation mechanism to the midpoint approximation, using a continuous solution branch to couple error control with solvability of the implicit updates.

\subsection{Semi-discrete error analysis}

The main result of this subsection is the following theorem.

\begin{theorem}\label{thm:sd-conv-m-gt-3over2}
	Let \(m>3/2\), and let
	\[
	u \in C([0,T];H^m(\mathbb T))
	\]
	be a solution of \eqref{eq:KN-DNLS}. Let
	\(u_N: [0,T] \to V_N\) be the Fourier--Galerkin semi-discrete solution with initial data
	\[
	u_N(0)=\Pi_N u(0).
	\]
	Then there exist constants \(N_0\in\mathbb N\) and \(C_T>0\) independent of \(N\), such that for all \(N\ge N_0 %
	\),
	\[
	\sup_{0\le t\le T}\|u(t)-u_N(t)\|_{L^2(\mathbb T)}
	\le
	C_T N^{1-m}.
	\]
\end{theorem}

We now prove Theorem~\ref{thm:sd-conv-m-gt-3over2} through several auxiliary results. We begin with two elementary lemmas.

\begin{lemma}\label{lem:F-H1-Lipschitz}
	For \(u,v\in W^{1,\infty}(\mathbb T)\), let \(F(w)=|w|^2w\). Then
	\[
	\|(F(u)-F(v))_x\|_{L^2}
	\le
	C\bigl(\|u\|_{W^{1,\infty}}^2+\|v\|_{W^{1,\infty}}^2\bigr)
	\|u-v\|_{H^1}.
	\]
\end{lemma}

\begin{proof}
	We write
	\[
	F(u)-F(v)
	=
	(u-v)|u|^2+uv(\overline u-\overline v)+|v|^2(u-v).
	\]
	Hence,
	\begin{align*}
		\|(F(u)-F(v))_x\|_{L^2}
		\le\;&
		\|((u-v)|u|^2)_x\|_{L^2}
		+\|(uv(\overline u-\overline v))_x\|_{L^2}\\
		&+
		\|(|v|^2(u-v))_x\|_{L^2}\\
		\le\;&
		\|(u-v)_x\|_{L^2}\||u|^2\|_{L^\infty}
		+
		\|u-v\|_{L^2}\|(|u|^2)_x\|_{L^\infty}\\
		&+
		\|uv\|_{L^\infty}\|(u-v)_x\|_{L^2}
		+
		\|(uv)_x\|_{L^\infty}\|u-v\|_{L^2}\\
		&+
		\||v|^2\|_{L^\infty}\|(u-v)_x\|_{L^2}
		+
		\|(|v|^2)_x\|_{L^\infty}\|u-v\|_{L^2}\\
		\le\;&
		C\bigl(\|u\|_{W^{1,\infty}}^2+\|v\|_{W^{1,\infty}}^2\bigr)\|u-v\|_{H^1}.
	\end{align*}
\end{proof}

\begin{lemma}[Inverse inequality~\cite{shenjie}]\label{lem:proj-inv}
	For any \(\varphi_N\in V_N\),
	\[
	\|\varphi_N\|_{L^\infty}
	\le
	C N^{1/2}\|\varphi_N\|_{L^2},
	\qquad
	\|(\varphi_N)_x\|_{L^\infty}
	\le
	C N^{3/2}\|\varphi_N\|_{L^2}.
	\]
	Consequently,
	\[
	\|\varphi_N\|_{W^{1,\infty}}
	\le
	C N^{3/2}\|\varphi_N\|_{L^2}.
	\]
\end{lemma}

As usual, we decompose the semi-discrete error as
\[
u(t)-u_N(t)=\rho(t)+\theta(t),
\]
where
\begin{align*}
	\rho(t):=u(t)-\Pi_Nu(t),
	\qquad
	\theta(t):=\Pi_Nu(t)-u_N(t).
\end{align*}
By Proposition~\ref{prop-projection}, the projection error satisfies
\begin{equation}\label{rho_est}
	\|\rho(t)\|_{H^s}
	\le
	C N^{\,s-m}\|u(t)\|_{H^m},
	\qquad 0\le s\le m.
\end{equation}

The main difficulty is to estimate \(\theta\).
The next proposition derives a differential inequality whose coefficient depends on \(\|u\|_{W^{1,\infty}}\), \(\|\Pi_Nu\|_{W^{1,\infty}}\), and \(\|\theta\|_{L^\infty}\).

\begin{proposition}\label{prop_theta}
	Let \(u\) and \(u_N\) satisfy the hypotheses of
	Theorem~\ref{thm:sd-conv-m-gt-3over2}.
	Let
	\[
	v:=\Pi_Nu,\qquad
	\rho:=u-v,\qquad
	\theta:=v-u_N,
	\qquad
	X(t):=\|\theta(t)\|_{L^2},
	\]
	and define
	\[
	K(t):=
	1+\|u(t)\|_{W^{1,\infty}}^2
	+\|v(t)\|_{W^{1,\infty}}^2
	+\|\theta(t)\|_{L^\infty}^2.
	\]
	Then \(X\) is absolutely continuous and satisfies, for almost every
	\(t\in[0,T]\),
	\begin{equation}\label{diff_est}
		X'(t)
		\le
		C K(t)
		\Bigl(
		X(t)+N^{1-m}\|u(t)\|_{H^m}
		\Bigr).
	\end{equation}
\end{proposition}

\begin{proof}
	Since \(H^m(\mathbb T)\) is a Banach algebra for \(m>3/2\),
	\[
	F(u):=|u|^2u\in C([0,T];H^m(\mathbb T)).
	\]
	The right-hand side of \eqref{eq:KN-DNLS} thus satisfies
	\[
	iu_{xx}-(F(u))_x
	\in C([0,T];H^{m-2}(\mathbb T)).
	\]
	The equation \(u_t=iu_{xx}-(F(u))_x\) holds in \(\mathcal D'((0,T);H^{m-2}(\mathbb T))\). Its right-hand side represents the distributional time derivative of \(u\) as a continuous \(H^{m-2}(\mathbb T)\)-valued function. The Banach-valued fundamental theorem of calculus gives
	\[
	u\in C^1([0,T];H^{m-2}(\mathbb T)).
	\]
	For each fixed \(N\), the finite-rank projection
	\[
	\Pi_N:H^{m-2}(\mathbb T)\longrightarrow V_N
	\]
	is continuous. Hence
	\(
	v_t=\Pi_Nu_t\in C([0,T];V_N)
	\)
	for each fixed \(N\). Proposition~\ref{semi-GWP} also gives \(u_N\in C^1([0,T];V_N)\), so
	\(
	\theta\in C^1([0,T];V_N)
	\) and satisfies
	\[
	\theta_t
	=
	i\theta_{xx}
	-\Pi_N\bigl(F(u)-F(u_N)\bigr)_x.
	\]
	Thus \(\|\theta(t)\|_{L^2}^2\in C^1([0,T])\), and \(X(t)=\|\theta(t)\|_{L^2}\) is absolutely continuous.
	Using the self-adjointness of \(\Pi_N\), the fact that
	\(\theta\in V_N\), and periodic integration by parts, we obtain
	\begin{align*}
		\frac12\frac{d}{dt}\|\theta\|_{L^2}^2
		&=
		-\Re
		\langle (F(u)-F(v))_x,\theta\rangle \\
		&\quad
		+\Re
		\langle F(v)-F(u_N),\theta_x\rangle .
	\end{align*}
	By Lemma~\ref{lem:F-H1-Lipschitz},
	\begin{align*}
		\bigl|
		\Re\langle(F(u)-F(v))_x,\theta\rangle
		\bigr|
		&\le
		\|(F(u)-F(v))_x\|_{L^2}\|\theta\|_{L^2}\\
		&\le
		C\Bigl(
		\|u\|_{W^{1,\infty}}^2+
		\|v\|_{W^{1,\infty}}^2
		\Bigr)
		\|\rho\|_{H^1}\|\theta\|_{L^2}.
	\end{align*}
	Since \(u_N=v-\theta\), direct expansion leads to
	\[
	\begin{aligned}
		F(v)-F(u_N)
		={}&2|v|^2\theta+v^2\overline{\theta}
		-2v|\theta|^2-\overline v\,\theta^2
		+|\theta|^2\theta .
	\end{aligned}
	\]
	Periodic integration by parts gives
	\begin{align*}
		\Re
		\langle F(v)-F(u_N),\theta_x\rangle
		&=
		-\int_{\mathbb T}(|v|^2)_x|\theta|^2\,dx
		-\Re\int_{\mathbb T}
		vv_x\overline{\theta}^{\,2}\,dx
		+\Re\int_{\mathbb T}
		\overline{v_x}\theta|\theta|^2\,dx.
	\end{align*}
	Then one gets
	\begin{align*}
		\bigl|
		\Re
		\langle F(v)-F(u_N),\theta_x\rangle
		\bigr|
		\le
		C\Bigl(
		\|v\|_{W^{1,\infty}}^2+
		\|\theta\|_{L^\infty}^2
		\Bigr)\|\theta\|_{L^2}^2.
	\end{align*}
	Putting the above derivations together gives
	\[
	\frac12\frac{d}{dt}X^2
	\le
	C K(t)X^2
	+
	C K(t)\|\rho\|_{H^1}X.
	\]
	Using the projection estimate
	\[
	\|\rho(t)\|_{H^1}
	\le
	C N^{1-m}\|u(t)\|_{H^m},
	\]
	we obtain
	\[
	\frac12\frac{d}{dt}X^2
	\le
	C K(t)
	\Bigl(
	X+N^{1-m}\|u(t)\|_{H^m}
	\Bigr)X.
	\]
	At almost every point where \(X>0\), division by \(X\) gives
	\eqref{diff_est}. Since \(X\) is absolutely continuous,
	\(X'=0\) holds almost everywhere on the level set \(\{X=0\}\).
	Thus \eqref{diff_est} holds almost everywhere on \([0,T]\).
\end{proof}

The next step is to control \(K(t)\).

\begin{proposition}\label{prop_K}
	Let \(v\), \(\theta\), and \(K\) be as given in
	Proposition~\ref{prop_theta}.
	Then
	\begin{equation}\label{est_K}
		K(t)\le A+BN\|\theta(t)\|_{L^2}^2,
	\end{equation}
	where \(A,B>0\) are independent of \(N\).
\end{proposition}

\begin{proof}
	Set
	\(
	U_{\sup,m}=\sup\limits_{0\le t\le T}\|u(t)\|_{H^m}.
	\)
	Since \(m>3/2\), the Sobolev embedding
	\[
	H^m(\mathbb T)\hookrightarrow W^{1,\infty}(\mathbb T)
	\]
	and the \(H^m\)-stability of \(\Pi_N\) imply
	\[
	\|u(t)\|_{W^{1,\infty}}
	+
	\|\Pi_Nu(t)\|_{W^{1,\infty}}
	\le
	C U_{\sup,m}.
	\]
	Moreover, since \(\theta(t)\in V_N\), the inverse inequality gives
	\[
	\|\theta(t)\|_{L^\infty}
	\le
	C N^{1/2}\|\theta(t)\|_{L^2}.
	\]
	Consequently,
	\[
	K(t)
	\le
	1+C \big(U_{\sup,m}\big)^2
	+C N\|\theta(t)\|_{L^2}^2,
	\]
	which proves \eqref{est_K}.
\end{proof}

The differential inequality in Proposition~\ref{prop_theta} and the bound in Proposition~\ref{prop_K} can be closed by a bootstrap argument (see, e.g., \cite{HoldenKarlsenRisebroTao2011} and references therein). The condition \(m>3/2\) guarantees that the bootstrap factor \(N^{3/2-m}\) tends to zero as $N$ goes to infinity.

\begin{proposition}[Bootstrap estimate]\label{prop_X}
	Let \(X(t)=\|\theta(t)\|_{L^2}\), and suppose that the hypotheses of Propositions~\ref{prop_theta} and~\ref{prop_K} hold.
	Then, for all
	sufficiently large \(N\),
	\begin{equation}\label{Com-Ine}
		\sup_{0\le t\le T}X(t)
		\le
		C_TN^{1-m},
	\end{equation}
	where \(C_T>0\) is independent of \(N\).
\end{proposition}

\begin{proof}
	Define
	\[
	T_N^*
	:=
	\sup\Bigl\{
	0\le t\le T:
	N^{1/2}X(s)\le1
	\text{ for every }0\le s\le t
	\Bigr\}.
	\]
	The fact that \(u_N(0)=\Pi_Nu(0)\) implies \(X(0)=0\). Together with the continuity of \(X(t)\), this gives \(T_N^*>0\). On \([0,T_N^*]\), Proposition~\ref{prop_K} yields
	\[
	K(t)
	\le
	A+BNX(t)^2
	\le
	A+B.
	\]
	Proposition~\ref{prop_theta} then gives
	\[
	X'(t)
	\le
	C X(t)+C N^{1-m}\|u(t)\|_{H^m}
	\le
	C X(t)+C U_{\sup,m} N^{1-m}.
	\]
	Since \(X(0)=0\), applying Gronwall's inequality yields
	\[
	X(t)\le C_TN^{1-m},
	\qquad 0\le t\le T_N^*.
	\]
	Therefore,
	\[
	N^{1/2}X(t)
	\le
	C_TN^{3/2-m}.
	\]
	Because \(m>3/2\), we may choose \(N\) sufficiently large such that
	\[
	C_TN^{3/2-m}\le\frac12.
	\]
	Thus
	\[
	N^{1/2}X(t)\le\frac12,
	\qquad 0\le t\le T_N^*.
	\]
	If \(T_N^*<T\), this strict improvement and the continuity of \(X\)
	would allow the defining inequality to be extended beyond \(T_N^*\). This
	contradicts its definition. Hence \(T_N^*=T\), and
	\eqref{Com-Ine} follows.
\end{proof}

We are now ready to prove Theorem~\ref{thm:sd-conv-m-gt-3over2}.

\begin{proof}[Proof of Theorem~\ref{thm:sd-conv-m-gt-3over2}]
	By Proposition~\ref{prop-projection},
	\[
	\|\rho(t)\|_{L^2}
	\le
	C N^{-m}\|u(t)\|_{H^m}.
	\]
	By Proposition~\ref{prop_X},
	\[
	\|\theta(t)\|_{L^2}
	\le
	C_TN^{1-m},
	\qquad 0\le t\le T.
	\]
	Since
	\[
	u(t)-u_N(t)=\rho(t)+\theta(t),
	\]
	we conclude that
	\begin{align*}
		\|u(t)-u_N(t)\|_{L^2}
		&\le
		\|\rho(t)\|_{L^2}+\|\theta(t)\|_{L^2}\\
		&\le
		C N^{-m}\|u(t)\|_{H^m}
		+C_TN^{1-m}.
	\end{align*}
	Since \(N\ge N_0\ge1\) and
	\(\|u(t)\|_{H^m}\le U_{\sup,m}\), enlarging \(C_T\) if necessary yields
	\[
	\|u(t)-u_N(t)\|_{L^2}
	\le C_TN^{1-m}.
	\]
	This completes the proof.
\end{proof}

The factor \(N^{1-m}\) in this estimate comes from the \(H^1\)-bound on the nonlinear projection residual.

\subsection{Fully-discrete error analysis}

This subsection establishes the fully-discrete error estimate for the implicit midpoint approximation through a continuous solution branch of the midpoint equation.

To simplify the notation, we denote
\[
A_N(w)=iw_{xx}-\partial_x\Pi_NF(w)
\qquad {\rm and}\qquad
F(w)=|w|^2w.
\]
The initial data are given by
\[
U_N^0=v(0)=\Pi_Nu(0),
\]
where \(v=\Pi_Nu\) as specified previously. For simplicity, assume that \(T=M\tau\) for some integer \(M\ge1\). Otherwise, the last time step is shortened so that its right endpoint is \(T\).

We introduce a continuous temporal extension of the midpoint solution. Define
\[
\mathcal G_n(h,W)
:=
W-U_N^n-hA_N\left(\frac{W+U_N^n}{2}\right).
\]
Let \(W_n(h)\) satisfy the implicit equation
\begin{equation}\label{eq:continuous-midpoint}
	\mathcal G_n(h,W_n(h))=0,\qquad h\ge 0.
\end{equation}
We regard \(h\) as a continuation parameter and refer to \(W_n(h)\) as a solution branch of \eqref{eq:continuous-midpoint}. Since \(\mathcal G_n(0,U_N^n)=0\), the implicit function theorem yields a local solution branch starting at \(U_N^n\). Let \([0,h_{\max,n})\) be its maximal interval of continuation. We will show that this branch reaches \(h=\tau\) at each time step. The main result is the following theorem.

\begin{theorem}[Fully-discrete error estimate]
	\label{thm:fd-direct-midpoint}
	Let \(m>3/2\), and assume that
	\begin{enumerate}
		\item
		\(u\) is a solution of \eqref{eq:KN-DNLS} satisfying
		\[
		u\in
		C([0,T];H^m(\mathbb T))
		\cap C^1([0,T];H^1(\mathbb T))
		\cap C^3([0,T];L^2(\mathbb T));
		\]
		\item
		The initial approximation is given by
		\[
		U_N^0=\Pi_Nu(0).
		\]
		\item
		\(N\) is sufficiently large, \(\tau\) is sufficiently small, and
		\[
		N\bigl(N^{1-m}+\tau^2\bigr)^2
		\le c_0,
		\qquad
		\tau\Bigl(1+N^{3/2}\bigl(N^{1-m}+\tau^2\bigr)\Bigr)
		\le c_1
		\]
		for some sufficiently small constants \(c_0,c_1>0\).
	\end{enumerate}
	Then, at each time step, the continuous midpoint branch \eqref{eq:continuous-midpoint} starting from \(W_n(0)=U_N^n\) extends to \(h=\tau\), defining \(U_N^{n+1}=W_n(\tau)\). There is a constant \(C_T\) independent of \(N\) and \(\tau\), such that
	\[
	\max_{0\le t_n\le T}
	\|u(t_n)-U_N^n\|_{L^2}
	\le
	C_T\bigl(N^{1-m}+\tau^2\bigr).
	\]
\end{theorem}

We prove Theorem~\ref{thm:fd-direct-midpoint} by first establishing a continuation criterion for the midpoint branch and a consistency estimate, and then closing a bootstrap argument for the discrete error. The continuation criterion is as follows.

\begin{lemma}[Continuation of the midpoint branch]
	\label{lem:midpoint-branch}
	\leavevmode\par

	Assume there exist constants $R_0,R_1>0$ satisfying
	\[
	\left\| \frac{W_n(h)+U_N^n}{2} \right\|_{L^\infty} \le R_0,\qquad
	\left\| \partial_x \frac{W_n(h)+U_N^n}{2} \right\|_{L^\infty} \le R_1
	\]
	for every $0\le h < \min\{h_{\max,n},\tau\}$.
	Then there exists a constant $c>0$ independent of $N$ such that the condition
	\[
	c\tau R_0 R_1 \le \frac12
	\]
	implies $h_{\max,n}>\tau$. Consequently, $W_n(h)$ is well-defined over the interval $[0,\tau]$.
\end{lemma}

\begin{proof}
	For any \(z\in V_N\), the real Fr\'{e}chet derivative of \(F\) in the direction \(z\) is
	\[
	\frac{d}{d\epsilon}\bigg|_{\epsilon=0} F(w+\epsilon z)= F'(w)z=2|w|^2z+w^2\overline z,
	\]
	and hence
	\[
	A_N'(w)z
	=
	iz_{xx}
	-
	\partial_x\Pi_N\left(2|w|^2z+w^2\overline z\right).
	\]
	Using the commutation of \(\partial_x\) with \(\Pi_N\), the self-adjointness of \(\Pi_N\), and periodic integration by parts, we obtain
	\begin{align*}
		\Re\langle A_N'(w)z,z\rangle
		&=
		-\int_{\mathbb T}(|w|^2)_x|z|^2\,dx
		-\Re\int_{\mathbb T}ww_x\overline z^{\,2}\,dx.
	\end{align*}
	Consequently,
	\begin{equation}\label{Re-AN}
		\left|
		\Re\langle A_N'(w)z,z\rangle
		\right|
		\le
		c\|w\|_{L^\infty}\|w_x\|_{L^\infty}
		\|z\|_{L^2}^2.
	\end{equation}
	At \((h,W)=(0,U_N^n)\), the derivative of \(\mathcal G_n\) with respect to \(W\) is
	\[
	D_W\mathcal G_n(0,U_N^n)=I.
	\]
	The finite-dimensional implicit function theorem therefore gives a locally unique continuously differentiable branch starting from \((0,U_N^n)\), which means \(h_{\max,n}>0\).

	Let \(Y=(W_n+U_N^n)/2\). Since
	\(
	D_W\mathcal G_n(h,W_n)z
	=
	z-\frac h2A_N'(Y)z,
	\) estimate~\eqref{Re-AN} gives the coercivity bound
	\begin{align*}
		|\langle D_W\mathcal G_n(h,W_n)z,z\rangle|
		&\ge \Re\langle D_W\mathcal G_n(h,W_n)z,z\rangle \\
		&\ge \left(1-c hR_0R_1\right)\|z\|_{L^2}^2
		\ge \frac12\|z\|_{L^2}^2.
	\end{align*}
	Thus \(D_W\mathcal G_n(h,W_n)\) is injective and hence invertible on the finite-dimensional real space underlying \(V_N\). The coercivity estimate and the Cauchy--Schwarz inequality also give
	\[
	\bigl\|(D_W\mathcal G_n(h,W_n))^{-1}\bigr\|_{\mathcal L(V_N,V_N)}
	\le 2.
	\]
	Differentiating the implicit equation along the branch gives
	\[
	W_n'(h)
	=
	\bigl(D_W\mathcal G_n(h,W_n(h))\bigr)^{-1}A_N(Y(h)),\qquad \forall h\in [0,h_{\max,n}).
	\]
	For fixed \(N\), the bounds \(R_0\) and \(R_1\) in the assumptions, together with the equivalence of norms on \(V_N\), imply that \(A_N(Y(h))\) remains bounded. The inverse bound above then shows that \(W_n'(h)\) is also bounded.

	If \(h_{\max,n}\le\tau\), then \(W_n\) is Lipschitz on \([0,h_{\max,n})\) due to the boundedness of  \(W_n'(h)\) and therefore has a limit \(W_{\max,n}\in V_N\) as \(h\rightarrow h_{\max,n}\). By continuity, we have
	\(
	\mathcal G_n(h_{\max,n},W_{\max,n})=0
	\)
	at the endpoint. The same coercivity estimate ensures that the derivative remains invertible there, so the implicit function theorem extends the branch beyond \(h_{\max,n}\), a contradiction. Hence \(h_{\max,n}>\tau\).
\end{proof}

We will obtain the bounds required by this criterion from the error estimate. We first measure the residual of the projected exact solution in the midpoint equation. Define the endpoint averages
\[
\widehat u_n(h) = \frac{u(t_n+h)+u(t_n)}{2},
\qquad
\widehat v_n(h) = \frac{v(t_n+h)+v(t_n)}{2},
\qquad
0\le h\le \tau,
\]
and define the residual associated with Scheme-Mid and its continuous extension as
\begin{equation}\label{eq:residual}
	R_N(h;t_n)
	:=
	\frac{v(t_n+h)-v(t_n)}{h}
	-
	A_N\bigl(\widehat v_n(h)\bigr).
\end{equation}

\begin{lemma}
	\label{lem:fd-consistency-midpoint}
	Let \(m>3/2\), and let \(u\) be a solution of \eqref{eq:KN-DNLS} satisfying
	\[
	u\in
	C([0,T];H^m(\mathbb T))
	\cap C^1([0,T];H^1(\mathbb T))
	\cap C^3([0,T];L^2(\mathbb T)).
	\]
	Then there exists a constant \(C_R>0\), independent of \(N\), \(n\), and \(h\), such that
	\[
	\|R_N(h;t_n)\|_{L^2}
	\le
	C_R\left(
	N^{1-m}+h^2
	\right).
	\]
\end{lemma}

\begin{proof}
	Averaging \eqref{eq:KN-DNLS} at \(t_n\) and \(t_n+h\) gives
	\[
	i\bigl(\widehat u_n(h)\bigr)_{xx}
	=
	\frac{u_t(t_n+h)+u_t(t_n)}{2}
	+
	\partial_x
	\left(
	\frac{F(u(t_n+h))+F(u(t_n))}{2}
	\right).
	\]
	Since
	\[
	\widehat v_n(h)=\Pi_N\widehat u_n(h)
	\]
	and \(\Pi_N\) commutes with \(\partial_x\), we obtain
	\begin{align*}
		R_N(h;t_n)
		=&
		\Pi_N
		\left[
		\frac{u(t_n+h)-u(t_n)}{h}
		-
		\frac{u_t(t_n+h)+u_t(t_n)}{2}
		\right]
		\\
		&-
		\partial_x\Pi_N
		\left[
		\frac{F(u(t_n+h))+F(u(t_n))}{2}
		-
		F\bigl(\widehat u_n(h)\bigr)
		\right]
		\\
		&-
		\partial_x\Pi_N
		\left[
		F\bigl(\widehat u_n(h)\bigr)
		-
		F\bigl(\widehat v_n(h)\bigr)
		\right].
	\end{align*}

	The trapezoidal consistency estimate gives
	\[
	\left\|
	\frac{u(t_n+h)-u(t_n)}{h}
	-
	\frac{u_t(t_n+h)+u_t(t_n)}{2}
	\right\|_{L^2}
	\le
	C_Th^2.
	\]
	Since \(H^1(\mathbb T)\) is a Banach algebra and \(F\) is a smooth polynomial map,
	\begin{align*}
		\left\|
		\frac{F(u(t_n+h))+F(u(t_n))}{2}
		-
		F\bigl(\widehat u_n(h)\bigr)
		\right\|_{H^1}
		&\le
		C_T\|u(t_n+h)-u(t_n)\|_{H^1}^2 \\
		&\le
		C_Th^2.
	\end{align*}
	Finally, Lemma~\ref{lem:F-H1-Lipschitz} and the Fourier projection estimate imply
	\begin{align*}
		&
		\left\|
		\partial_x\Pi_N
		\left[
		F\bigl(\widehat u_n(h)\bigr)
		-
		F\bigl(\widehat v_n(h)\bigr)
		\right]
		\right\|_{L^2}
		\\
		&\qquad\le
		C_T
		\left\|
		\widehat u_n(h)-\Pi_N\widehat u_n(h)
		\right\|_{H^1}
		\le
		C_TN^{1-m}.
	\end{align*}
	Combining the above estimates yields
	\[
	\|R_N(h;t_n)\|_{L^2}
	\le
	C_R\left(
	N^{1-m}+h^2
	\right).
	\]
\end{proof}

At the time nodes \(t_n=n\tau\), decompose the total error as
\[
u(t_n)-U_N^n
=
[u(t_n)-v(t_n)]+[v(t_n)-U_N^n].
\]
The first term is the projection error; the second is the discrete error \(e_{\rm{dis},n}=v(t_n)-U_N^n\). To estimate the latter, we will show that the midpoint branch extends to \(h=\tau\) at every step. Along this branch, define
\[
e_n(h) = v(t_n+h)-W_n(h),
\qquad \forall 0\le h  \le \tau.
\]
The endpoint identities \(e_n(0)=e_{\rm{dis},n}\) and \(e_n(\tau)=e_{n+1}(0)\) connect the branchwise estimate to the error at successive time nodes.

\begin{proposition}[Estimate of the discrete error]
	\label{prop:fd-discrete-error}
	\leavevmode\par

	Suppose the assumptions of Lemma~\ref{lem:fd-consistency-midpoint} hold. Let \(N\) be sufficiently large and \(\tau\) sufficiently small, and assume that the following mesh conditions hold with constants \(c_0,c_1>0\) independent of \(N\) and \(\tau\):
	\begin{equation}\label{mesh-cond}
		N\bigl(N^{1-m}+\tau^2\bigr)^2
		\le c_0,
		\qquad
		\tau\Bigl(1+N^{3/2}\bigl(N^{1-m}+\tau^2\bigr)\Bigr)
		\le c_1.
	\end{equation}
	Then the continuous midpoint branch \eqref{eq:continuous-midpoint} starting from \(U_N^n\) extends to \(h=\tau\) at every time step, and
	\[
	\max_{0\le n\le M}
	\|e_{\rm{dis},n}\|_{L^2}
	\le
	C_T\bigl(N^{1-m}+\tau^2\bigr).
	\]
\end{proposition}

\begin{proof}
	Let
	\[
	E_{N,\tau}:=N^{1-m}+\tau^2.
	\]
	Fix a sufficiently large constant \(C>0\), and define
	\[
	B_n:=\frac{(1+4C\tau)^n-1}{2},
	\qquad
	B_T:=\frac{e^{4CT}-1}{2}.
	\]
	Since \(n\tau\le T\), we have \(B_n\le B_T\).

	We prove by induction that
	\[
	\|e_n(0)\|_{L^2}\le B_nE_{N,\tau},
	\qquad 0\le n\le M,
	\]
	and that the midpoint branch starting from \(U_N^n\) extends to \(h=\tau\).

	For \(n=0\), the claim follows from
	\[
	e_0(0)=v(0)-U_N^0=0.
	\]
	Now fix \(n\) and assume that \(U_N^n\) has been defined and
	\[
	\|e_n(0)\|_{L^2}\le B_nE_{N,\tau}.
	\]
	The local implicit function theorem gives a locally unique midpoint branch
	\(W_n(h)\) on a maximal interval \(0\le h<h_{\max,n}\). We divide the
	remaining argument into four steps.

	\noindent
	\textbf{Step 1: Error propagation on the maximal interval.}

	Define
	\[
	\widehat e_n(h):=\frac{e_n(h)+e_n(0)}{2}.
	\]
	For \(0<h<h_{\max,n}\), the definition of the residual gives
	\[
	\frac{v(t_n+h)-v(t_n)}{h}
	=
	A_N\bigl(\widehat v_n(h)\bigr)+R_N(h;t_n),
	\]
	where
	\[
	\|R_N(h;t_n)\|_{L^2}
	\le C\bigl(N^{1-m}+h^2\bigr).
	\]
	Subtracting the equation satisfied by \(W_n(h)\), we obtain
	\[
	\frac{e_n(h)-e_n(0)}{h}
	=
	A_N\bigl(\widehat v_n(h)\bigr)
	-
	A_N\left(\frac{W_n(h)+U_N^n}{2}\right)
	+
	R_N(h;t_n).
	\]
	Taking the real part of the \(L^2\)-inner product with \(\widehat e_n(h)\) and using the same cancellation as in the proof of Proposition~\ref{prop_theta}, we obtain
	\[
	\frac{\|e_n(h)\|_{L^2}^2-\|e_n(0)\|_{L^2}^2}{2h}
	\le
	2K_n(h)\|\widehat e_n(h)\|_{L^2}^2
	+
	\|R_N(h;t_n)\|_{L^2}\|\widehat e_n(h)\|_{L^2},
	\]
	where
	\[
	K_n(h)
	\le
	C\left(1+N\|\widehat e_n(h)\|_{L^2}^2\right).
	\]
	Under the condition
	\begin{equation}\label{eq:K-assumption}
		N\|\widehat e_n(h)\|_{L^2}^2\le1,
	\end{equation}
	the coefficient \(K_n(h)\) is uniformly bounded. Using
	\(\displaystyle
	\|\widehat e_n(h)\|_{L^2}
	\le
	\big[\|e_n(h)\|_{L^2}+\|e_n(0)\|_{L^2}\big]/2,
	\)
	we obtain
	\begin{align*}
		\|e_n(h)\|_{L^2}-\|e_n(0)\|_{L^2}
		\le{}&
		Ch\bigl(\|e_n(h)\|_{L^2}+\|e_n(0)\|_{L^2}\bigr) \\
		&+Ch\bigl(N^{1-m}+h^2\bigr).
	\end{align*}
	If \(\tau\) is sufficiently small so that \(C\tau\le1/2\), we obtain the error propagation inequality
	\begin{equation}\label{eq:error-propagation}
		\|e_n(h)\|_{L^2}
		\le
		(1+4Ch)\|e_n(0)\|_{L^2}
		+
		2Ch\bigl(N^{1-m}+h^2\bigr).
	\end{equation}

	\noindent
	\textbf{Step 2: Error estimate on the maximal interval.}

	Define
	\[
	h_n^*
	:=
	\sup\left\{
	0\le h<\min\{h_{\max,n},\tau\}:
	N^{1/2}\|e_n(s)\|_{L^2}\le1
	\ \text{for all }0\le s\le h
	\right\}.
	\]
	By the induction hypothesis and the first mesh condition,
	\[
	N^{1/2}\|e_n(0)\|_{L^2}
	\le
	B_TN^{1/2}E_{N,\tau}
	\le
	B_T\sqrt{c_0}.
	\]
	Choosing \(c_0\) sufficiently small, we may ensure that
	\[
	N^{1/2}\|e_n(0)\|_{L^2}\le\frac12.
	\]
	Hence \(h_n^*>0\) by continuity.
	For \(0\le h<h_n^*\), the definition of \(h_n^*\) implies
	\[
	N\|\widehat e_n(h)\|_{L^2}^2\le1,
	\]
	so \eqref{eq:error-propagation} applies. Using \(h\le\tau\) and the induction hypothesis gives
	\[
	\begin{aligned}
		\|e_n(h)\|_{L^2}
		&\le
		(1+4Ch)B_nE_{N,\tau}+2ChE_{N,\tau} \\
		&\le
		(1+4C\tau)B_nE_{N,\tau}+2C\tau E_{N,\tau} \\
		&=
		B_{n+1}E_{N,\tau}
		\le
		B_TE_{N,\tau}.
	\end{aligned}
	\]
	Using the first mesh condition once more, we obtain
	\[
	N^{1/2}\|e_n(h)\|_{L^2}
	\le
	B_TN^{1/2}E_{N,\tau}
	\le\frac12,
	\qquad 0\le h<h_n^*.
	\]
	Therefore, the error remains strictly below the stopping threshold. By continuity, the estimate extends throughout the branch up to \(\min\{h_{\max,n},\tau\}\).

	\noindent
	\textbf{Step 3: Extension of the error estimate to \(h=\tau\).}

	Set
	\[
	Y_n(h)
	:=
	\frac{W_n(h)+U_N^n}{2}
	=
	\widehat v_n(h)-\widehat e_n(h).
	\]
	The regularity of \(u\), the stability of \(\Pi_N\), and the inverse inequality
	give
	\[
	\|Y_n(h)\|_{L^\infty}
	\le
	C+CN^{1/2}\|\widehat e_n(h)\|_{L^2}
	\le C
	=:R_0.
	\]
	Furthermore, the sharper estimate obtained in Step~2 yields
	\[
	\|\widehat e_n(h)\|_{L^2}
	\le
	B_TE_{N,\tau}.
	\]
	Hence
	\[
	\begin{aligned}
		\|\partial_xY_n(h)\|_{L^\infty}
		&\le
		C+CN^{3/2}\|\widehat e_n(h)\|_{L^2} \\
		&\le
		C_T\left(1+N^{3/2}E_{N,\tau}\right)
		=:R_1.
	\end{aligned}
	\]
	Therefore,
	\[
	R_0R_1
	\le
	C_T\left(1+N^{3/2}E_{N,\tau}\right).
	\]
	By the second mesh condition, \(c_1\) can be chosen sufficiently small so that
	\[
	c\tau R_0R_1\le\frac12.
	\]
	Lemma~\ref{lem:midpoint-branch} then excludes the possibility
	\(h_{\max,n}\le\tau\). Thus
	\[
	h_n^*=\tau.
	\]

	\noindent
	\textbf{Step 4: Error estimate over
		$[0,T]$.}

	The branch therefore exists on the whole interval \([0,\tau]\), and we may
	define
	\[
	U_N^{n+1}:=W_n(\tau).
	\]
	By continuity, the estimate from Step~2 remains valid at \(h=\tau\). We conclude that
	\[
	\|e_{n+1}(0)\|_{L^2}
	=
	\|e_n(\tau)\|_{L^2}
	\le
	B_{n+1}E_{N,\tau}.
	\]
	This closes the induction.

	Consequently, all midpoint branches can be constructed successively up to time
	\(T\), and
	\[
	\max_{0\le n\le M}\|e_{\rm{dis},n}\|_{L^2}
	=\max_{0\le n\le M}\|e_n(0)\|_{L^2}
	\le
	B_TE_{N,\tau}
	\le
	C_T\bigl(N^{1-m}+\tau^2\bigr).
	\]
	This completes the proof.
\end{proof}

Combining the discrete error estimate with the projection estimate proves Theorem~\ref{thm:fd-direct-midpoint}.

\begin{proof}[Proof of Theorem~\ref{thm:fd-direct-midpoint}]
	The Fourier projection estimate gives
	\[
	\|u(t_n)-\Pi_Nu(t_n)\|_{L^2}
	\le
	CN^{-m}\|u(t_n)\|_{H^m}
	\le
	C_TN^{-m}.
	\]
	By Proposition~\ref{prop:fd-discrete-error},
	\[
	\|\Pi_Nu(t_n)-U_N^n\|_{L^2}
	=\|e_n(0)\|_{L^2}
	\le
	C_T\bigl(N^{1-m}+\tau^2\bigr).
	\]
	Therefore,
	\begin{align*}
		\|u(t_n)-U_N^n\|_{L^2}
		&\le
		\|u(t_n)-\Pi_Nu(t_n)\|_{L^2}
		+
		\|\Pi_Nu(t_n)-U_N^n\|_{L^2}
		\\
		&\le
		C_TN^{-m}
		+
		C_T\bigl(N^{1-m}+\tau^2\bigr)
		\\
		&\le
		C_T\bigl(N^{1-m}+\tau^2\bigr).
	\end{align*}
	This completes the proof.
\end{proof}

\begin{remark}
	The two mesh conditions in Theorem~\ref{thm:fd-direct-midpoint} have different origins. The condition
	\[
	N\bigl(N^{1-m}+\tau^2\bigr)^2\le c_0
	\]
	closes the \(L^\infty\)-based error bootstrap argument, whereas
	\[
	\tau\Bigl(1+N^{3/2}\bigl(N^{1-m}+\tau^2\bigr)\Bigr)
	\le c_1
	\]
	guarantees the unique continuation of the continuous midpoint branch. For fixed \(m>3/2\) and sufficiently large \(N\), a simple sufficient power-law coupling is
	\[
	\tau\lesssim
	N^{-\max\{1/2,\,5/2-m\}}.
	\]
	This condition is substantially weaker than the familiar CFL-type restriction \(\tau\lesssim N^{-2}\) associated with discretizations of the system with first-order temporal and second-order spatial derivatives.
\end{remark}

\begin{remark}
	As a first step in the error analysis of Scheme-AVF, an \(L^2\)-energy argument yields an error estimate for \(m>5/2\) under the mesh condition
	\[
	\tau\lesssim
	N^{-1}.\,
	\]
	A more refined analysis may benefit from the use of a Hamiltonian-induced norm.
\end{remark}

\section{Numerical experiments}
\label{sec:numerics}

We first examine the spatial convergence of the Fourier--Galerkin approximation for initial data with prescribed Fourier decay. We then investigate the long-time behavior and conservation properties of the midpoint and AVF discretizations.

\subsection{Semi-discrete order test}

We consider the periodic domain \(\mathbb T=[0,2\pi]\) and take the initial value
\[
u_0(x) = \sum_{k\in\mathbb Z}(1+k^2)^{-(m+1/2+\epsilon)/2} \hat g_k e^{ikx} \in H^{m}(\mathbb{T}),
\]
where \(\epsilon>0\) is a small constant and \(\hat g_k\) are random complex coefficients uniformly distributed in the square \([-1,1]+i[-1,1]\). We take \(\epsilon=0.1\) and test the regularity indices \(m=5/2\), \(m=3/2\), and \(m=1\) to examine the effect of the Fourier decay on spatial convergence.

To examine the spatial convergence rate of the semi-discretization, we compute the numerical solution at the final time \(T=1\) using the fourth-order Runge--Kutta method (RK4) with time step size \(\tau=10^{-5}\) to make the temporal error small compared with the spatial error. As a reference solution, we use the same time integrator on a finer Fourier grid.

Let \(u_N(T)\) denote the numerical solution obtained with Fourier resolution \(N\), and let \(u_{\mathrm{ref}}(T)\) be the reference solution. We measure the error in the discrete \(L^2\)-norm:
\[
E_N := \|u_N(T)-u_{\mathrm{ref}}(T)\|_{L^2}.
\]
The numerical order of convergence is computed by
\[
NOC=-\frac{\log(E_{N_1})-\log(E_{N_2})}{\log(N_1)-\log(N_2)}.
\]
The numerical results are reported in Table~\ref{tab:semi-discrete-orders}.
\begin{table}[htbp]
	\centering
	\caption{Spatial errors and observed convergence orders for the
		semi-discrete method.}
	\label{tab:semi-discrete-orders}
	\small
	\setlength{\tabcolsep}{4pt}
	\begin{tabular}{@{}crrrrrr@{}}
		\hline
		& \multicolumn{2}{c}{\(m=5/2\)}
		& \multicolumn{2}{c}{\(m=3/2\)}
		& \multicolumn{2}{c}{\(m=1\)} \\
		\cline{2-3}\cline{4-5}\cline{6-7}
		\(N\)
		& \(E_N\) & \(\mathrm{NOC}\)
		& \(E_N\) & \(\mathrm{NOC}\)
		& \(E_N\) & \(\mathrm{NOC}\) \\
		\hline
		17
		& \(5.7821\times10^{-3}\) & --
		& \(6.9089\times10^{-2}\) & --
		& \(2.6792\times10^{-1}\) & -- \\

		33
		& \(1.3098\times10^{-3}\) & 2.1422
		& \(2.7798\times10^{-2}\) & 1.3135
		& \(1.4005\times10^{-1}\) & 0.9359 \\

		65
		& \(2.1929\times10^{-4}\) & 2.5784
		& \(9.2038\times10^{-3}\) & 1.5947
		& \(6.5820\times10^{-2}\) & 1.0893 \\

		129
		& \(3.4330\times10^{-5}\) & 2.6753
		& \(2.8797\times10^{-3}\) & 1.6763
		& \(2.9392\times10^{-2}\) & 1.1631 \\

		257
		& \(6.0921\times10^{-6}\) & 2.4945
		& \(9.8480\times10^{-4}\) & 1.5480
		& \(1.3677\times10^{-2}\) & 1.1037 \\
		\hline
	\end{tabular}
\end{table}

The results show clear algebraic spatial convergence across the tested regularity range. For the data considered here, the observed orders are consistent with the Fourier-tail behavior of the initial data.

\subsection{Long-time behavior of fully-discrete methods}

We compare Scheme-Mid and Scheme-AVF with a second-order exponential time-differencing method (ETD2)~\cite{HochbruckOstermann2010}. All three methods are applied to the same Fourier--Galerkin semi-discrete system. Writing
\[
\mathcal L_Nw=iw_{xx},\qquad
\mathcal B_N(w)=-\partial_x\Pi_N(|w|^2w),
\]
the ETD2 scheme is given by
\begin{align}\label{eq:etd2-comparison}
	Y_N^n&=e^{\tau\mathcal L_N}U_N^n
	+\tau\varphi_1(\tau\mathcal L_N)\mathcal B_N(U_N^n),\\
	U_N^{n+1}&=Y_N^n+\tau\varphi_2(\tau\mathcal L_N)
	\bigl(\mathcal B_N(Y_N^n)-\mathcal B_N(U_N^n)\bigr),\nonumber
\end{align}
where \(\varphi_1(z)=(e^z-1)/z\) and \(\varphi_2(z)=(e^z-1-z)/z^2\), with their continuous extensions at \(z=0\). The exponential and the \(\varphi\)-functions act diagonally in Fourier coordinates, so ETD2 provides a simple explicit method for comparison.

To investigate the long-time behavior of the fully-discrete schemes, we consider the bright solitary-wave profile~\cite{bahouri2022global} of the form
\[
u(x,t)=R(y)\,e^{i(\omega t+\theta(y))},
\qquad
y=x-ct-x_0,
\]
where
\[
R(y)
=
\left(
\frac{4\beta^2}{A\cosh(2\beta y)-\frac{c}{2}}
\right)^{1/2},
\qquad
\theta(y)
=
\frac{c}{2}y
-
3\arctan\bigl(\kappa\tanh(\beta y)\bigr)
+\theta_0,
\]
and
\[
A=\sqrt{\beta^2+\frac{c^2}{4}},
\qquad
\omega=\beta^2+\frac{c^2}{4},
\qquad
\kappa
=
\sqrt{\frac{A+\frac{c}{2}}{A-\frac{c}{2}}}.
\]
Here \(\beta>0\) determines the width and amplitude of the solitary wave, \(c\) is the wave speed, \(x_0\) is the initial center, and \(\theta_0\) is a constant phase shift.

Certain periodic traveling waves converge to solitary waves in the large-period limit~\cite{hayashi2019long}. This motivates using the localized profile above to construct periodic initial data. We periodize the profile at \(t=0\) and use the same Fourier projection as the initial approximation for all three methods.

In the experiment below, we take the periodic interval \([0,12\pi]\) and choose
\[
\beta=\frac12,\qquad c=\frac1{10},\qquad \theta_0=0,\qquad x_0=6\pi.
\]
The numerical solutions are computed up to the final time \(T=1000\), with Fourier resolution \(N=129\) and a common time step \(\tau=5\times10^{-3}\).

\begin{figure}[htbp]
	\centering
	\includegraphics[width=\textwidth]{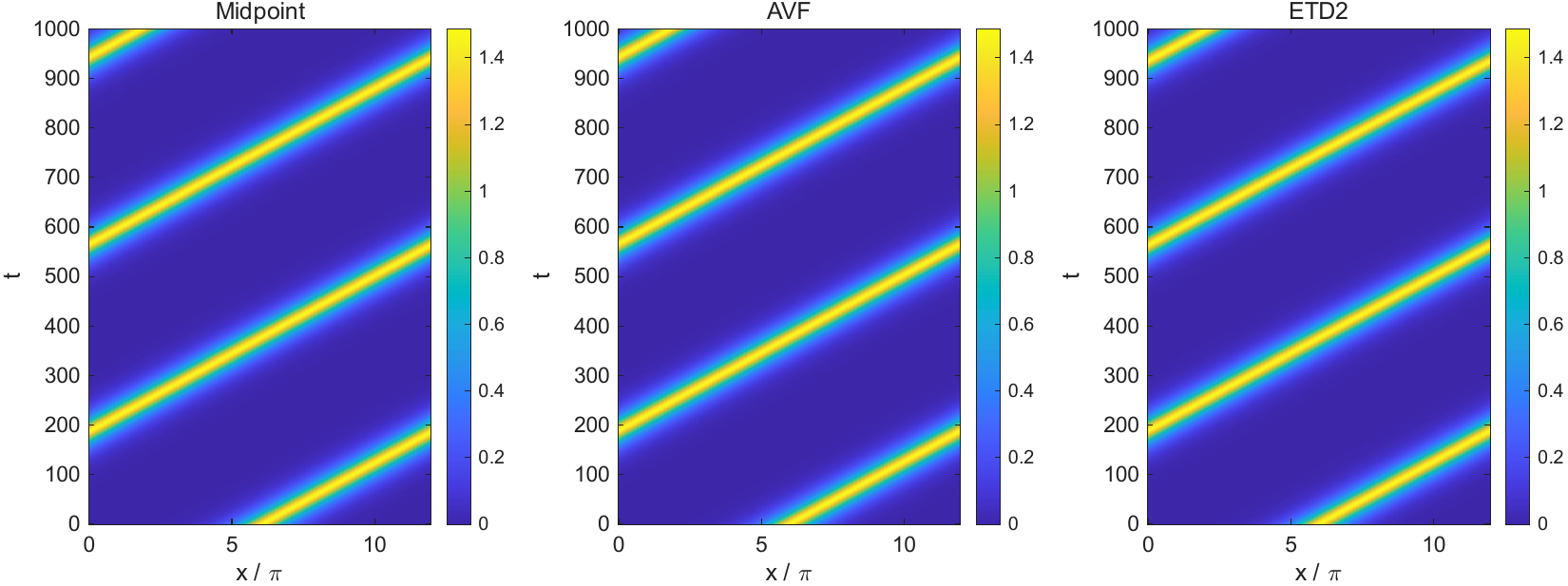}
	\caption{Time evolution of the wave amplitude \(|u(x,t)|\) for Scheme-Mid, Scheme-AVF, and ETD2, with \(N=129\), \(\tau=5\times10^{-3}\), and \(T=1000\).}
	\label{fig:waveforms}
\end{figure}

The numerical wave profiles are shown in Figure~\ref{fig:waveforms}. All three methods capture the propagation of the wave over the simulated time interval.

\begin{figure}[htbp]
	\centering
	\includegraphics[width=0.78\textwidth]{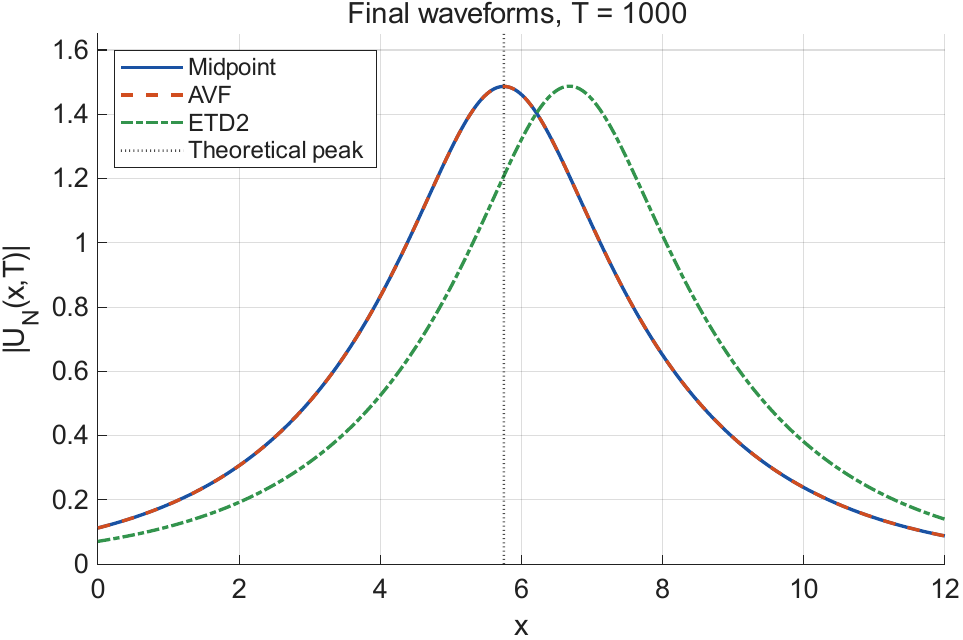}
	\caption{Final waveforms at \(T=1000\), shown near the wave peak in the physical coordinate \(x\). The vertical dotted line marks the peak position predicted by the solitary-wave formula.}
	\label{fig:final-wave-peaks}
\end{figure}

To examine the spatial phase accuracy more directly, Figure~\ref{fig:final-wave-peaks} compares the three waveforms at \(T=1000\) with the peak position predicted by the solitary-wave formula,
\[
x_{\mathrm{peak}}^{\mathrm{ref}}=(x_0+cT)\bmod L
\simeq 5.7522203923.
\]
The vertical dotted line marks the reference peak position. Table~\ref{tab:final-wave-peaks} reports the signed displacements of the numerical peaks, computed from the Fourier reconstructions. The peak shifts of Scheme-Mid and Scheme-AVF are of order \(10^{-3}\), whereas that of ETD2 is approximately \(0.93\). Thus, in this experiment, the structure-preserving methods exhibit smaller spatial phase shifts over the long time interval.
\begin{table}[htbp]
	\centering
	\caption{Numerical peak positions and signed displacements at \(T=1000\), relative to the solitary-wave prediction \(x_{\mathrm{peak}}^{\mathrm{ref}}\simeq5.7522203923\).}
	\label{tab:final-wave-peaks}
	\begin{tabular}{lcc}
		\hline
		Method & Peak position & Signed displacement \\
		\hline
		Scheme-Mid & 5.750896384 & \(-1.3240\times10^{-3}\) \\
		Scheme-AVF & 5.751313495 & \(-9.0690\times10^{-4}\) \\
		ETD2 & 6.681621542 & \(+9.2940\times10^{-1}\) \\
		\hline
	\end{tabular}
\end{table}

\begin{figure}[htbp]
	\centering
	\includegraphics[width=\textwidth]{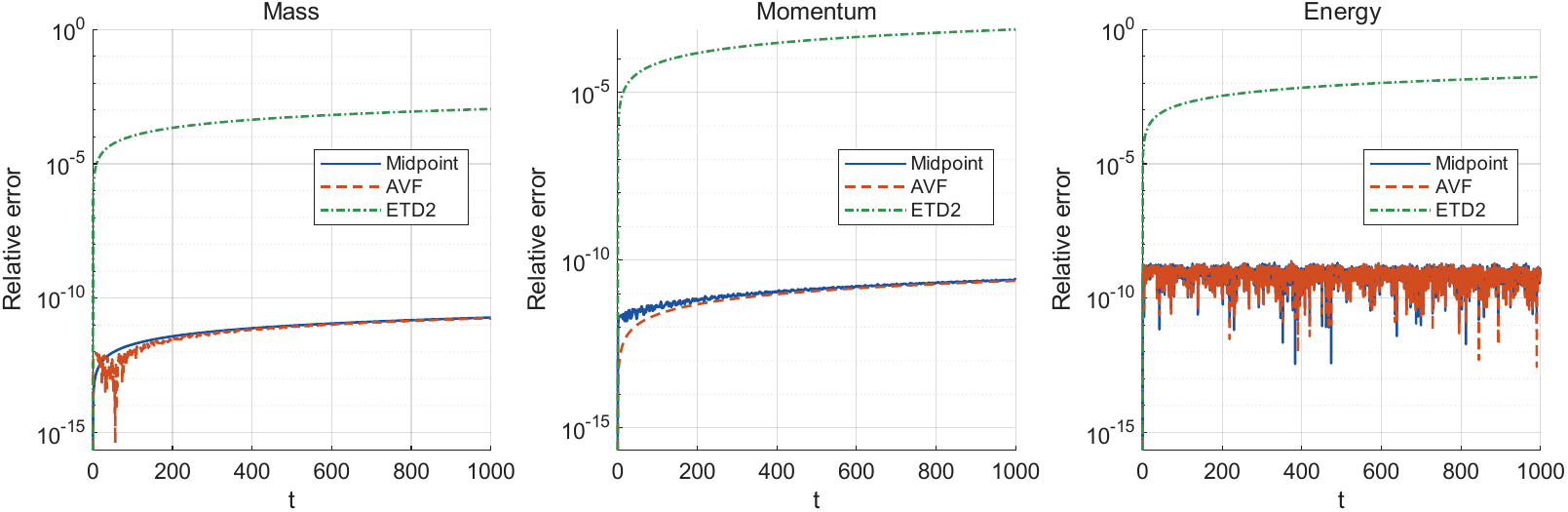}
	\caption{Relative errors of the mass, momentum, and energy for Scheme-Mid, Scheme-AVF, and ETD2 up to \(T=1000\).}
	\label{fig:mass-momentum-errors}
	\label{fig:energy-errors}
\end{figure}

Figure~\ref{fig:mass-momentum-errors} compares the relative errors of the mass, momentum, and energy. In agreement with Theorem~\ref{thm-full-con}, Scheme-Mid retains the mass and Scheme-AVF retains the momentum to high accuracy. Over the sampled interval, the mass error of Scheme-Mid and the momentum error of Scheme-AVF grow nearly linearly, while remaining small throughout the simulation. Their errors in the other invariants also remain small. By comparison, the ETD2 errors exhibit stronger accumulation over the long time interval.
Table~\ref{tab:longtime-invariants} reports the maximum relative errors over the sampled times.

\begin{table}[htbp]
	\centering
	\caption{Maximum relative invariant errors at the sampled times \(t_j=j/2\), \(j=0,\ldots,2000\), for \(N=129\) and \(\tau=5\times10^{-3}\).}
	\label{tab:longtime-invariants}
	\begin{tabular}{lccc}
		\hline
		Method & Mass & Momentum & Energy \\
		\hline
		Scheme-Mid & \(1.90\times10^{-11}\) & \(2.74\times10^{-11}\) & \(2.40\times10^{-9}\) \\
		Scheme-AVF & \(1.84\times10^{-11}\) & \(2.43\times10^{-11}\) & \(2.38\times10^{-9}\) \\
		ETD2 & \(1.10\times10^{-3}\) & \(7.35\times10^{-4}\) & \(1.71\times10^{-2}\) \\
		\hline
	\end{tabular}
\end{table}

\section{Conclusion}
\label{sec:conclusion}

In this work, we construct structure-preserving Fourier--Galerkin methods for the periodic KN-DNLSE equation by discretizing its Poisson bracket and restricting the Hamiltonian to the Fourier space. The resulting finite-dimensional Hamiltonian system preserves the Casimir functionals, mass, and momentum. The midpoint and AVF time discretizations retain mass and momentum, respectively, and both preserve the Casimirs.

Another main contribution is an error analysis for the derivative nonlinearity under low spatial regularity assumptions. By exploiting the cancellation structure of the nonlinear error relation and combining bootstrap and continuation arguments, we establish error estimates for the semi-discrete approximation and the fully-discrete midpoint method.

The numerical experiments confirm the spatial convergence of the Fourier--Galerkin approximation and illustrate the long-time conservation behavior of the structure-preserving methods. In comparison with ETD2, the midpoint and AVF methods exhibit smaller invariant errors and peak displacements over the simulated time interval.

Long-time error analysis is a central but really challenging topic for the structure-preserving algorithms of differential equations.  Combing backward error analysis (BEA) with some techniques in KAM theory and related perturbation theories, one can give  rigorous analyses on conservative schemes applied to  finite-dimensional Hamiltonian ODEs.
It lacks, however, a general unified theoretical setting to conduct similar studies even for semi-linear conservative PDEs where no derivative appears in nonlinearity; although several  (generalized) BEA methods (see,  \cite{GaucklerLubich2010,Gau} and references therein), e.g., the modulation Fourier expansion method, have been successfully applied to some special systems where restrictive conditions need to be imposed.
Developing a corresponding theory for DNLSE, while accounting for its derivative nonlinearity and geometric structure, is an important direction for future work.

\appendix

\section{Tri-Hamiltonian representation}
\label{app:tri-hamiltonian}

For completeness, we recall the tri-Hamiltonian representation underlying the Hamiltonian formulation used in Section~\ref{sec:galerkin}.
\begin{theorem}[Tri-Hamiltonian representation]
	\label{thm:tri-hamiltonian}
	\leavevmode\par

	Consider the system
	\begin{equation}\label{eq:KN-complex-system}
		U_t=
		\begin{pmatrix}
			q_t\\ r_t
		\end{pmatrix}
		=
		\begin{pmatrix}
			i q_{xx}-(q^2r)_x\\[1mm]
			-\,i r_{xx}-(q r^2)_x
		\end{pmatrix},
	\end{equation}
	where $U=(q,r)^T$ is a complex-valued vector function on \([0,\infty) \times \Omega\).
	Assume that
	\(\partial_x^{-1}\partial_x
	=
	\partial_x\partial_x^{-1}
	=I\).
	Then \eqref{eq:KN-complex-system} admits the following tri-Hamiltonian representation.
	\begin{equation*}
		U_t
		=
		J_0 \frac{\delta H_2}{\delta U}
		=
		J_1 \frac{\delta H_1}{\delta U}
		=
		J_2 \frac{\delta H_0}{\delta U},
	\end{equation*}
	where the Hamiltonian operators are
	\begin{equation*}
		J_0=
		\begin{pmatrix}
			q\partial_x^{-1}q & -i-q\partial_x^{-1}r\\
			i-r\partial_x^{-1}q & r\partial_x^{-1}r
		\end{pmatrix},
		\qquad
		J_1=
		\begin{pmatrix}
			0 & \partial_x\\
			\partial_x & 0
		\end{pmatrix},
	\end{equation*}
	and
	\begin{equation*}
		J_2=
		\begin{pmatrix}
			-\partial_x q\partial_x^{-1}q\partial_x &
			i\partial_x^2-\partial_x q\partial_x^{-1}r\partial_x\\[1mm]
			-\,i\partial_x^2-\partial_x r\partial_x^{-1}q\partial_x &
			-\partial_x r\partial_x^{-1}r\partial_x
		\end{pmatrix}.
	\end{equation*}
	The Hamiltonian functionals are
	\begin{equation*}
		H_0=\int_\Omega qr\,dx, \qquad  H_1=\int_\Omega
		\left[
		-\frac{i}{2}(q r_x-q_x r)
		-\frac12 q^2r^2
		\right]dx,
	\end{equation*}
	and
	\begin{equation*}
		H_2=\int_\Omega
		\left[
		q_x r_x
		+\frac{3i}{4}qr(q r_x-q_x r)
		+\frac12 q^3r^3
		\right]dx.
	\end{equation*}
	Moreover, the compatible Hamiltonian operators \(J_0\) and \(J_1\) generate an invertible hereditary recursion operator
	\begin{equation*}
		\mathcal R=J_1J_0^{-1}=J_2J_1^{-1},
		\qquad
		\mathcal R^{-1}=J_0J_1^{-1}=J_1J_2^{-1}.
	\end{equation*}
\end{theorem}
The representation follows from the calculations in \cite{ma1999inverse}, where \(q\) and \(r\) are real-valued; the same algebraic identities hold when they are treated as independent complex-valued variables. Under the physical reduction \(q=u\), \(r=\bar u\), the three Hamiltonians correspond, up to sign conventions, to the mass, momentum, and energy, respectively.

On the torus \(\mathbb T\), the identity
\[
\partial_x^{-1}\partial_x=\partial_x\partial_x^{-1}=I
\]
fails on the full function space because \(\partial_x\) has a nontrivial kernel. The inverse derivative can be interpreted on a subspace with this kernel removed. The operator \(J_1\) involves no inverse derivative and is the operator used in Section~\ref{sec:galerkin}.

\section*{Declarations}
\subsection*{Funding}
This work was partially supported by the National Natural
Science Foundation of China (Grant Nos. 11871271 and 12001283).

\subsection*{Competing interests}
The authors declare that they have no competing interests.
\subsection*{Data availability}
The numerical data supporting the findings of this study
are available from the corresponding author upon reasonable request.

\bibliographystyle{spmpsci}
\bibliography{ref}

@article{mjolhus1976modulational,
	title={On the modulational instability of hydromagnetic waves parallel to the magnetic field},
	author={Mj{\o}lhus, Einar},
	journal={J. Plasma Phys.},
	volume={16},
	number={3},
	pages={321--334},
	year={1976},
	publisher={Cambridge University Press}
}

@article{dysthe1979note,
	title={Note on a modification to the nonlinear Schr{\"o}dinger equation for application to deep water waves},
	author={Dysthe, Kristian B.},
	journal={Proc. Roy. Soc. London Ser. A},
	volume={369},
	number={1736},
	pages={105--114},
	year={1979},
	publisher={The Royal Society London}
}

@article{moses2007self,
	title={Self-steepening of ultrashort optical pulses without self-phase-modulation},
	author={Moses, Jeffrey and Malomed, Boris A. and Wise, Frank W.},
	journal={Phys. Rev. A},
	volume={76},
	number={2},
	pages={021802},
	year={2007},
	publisher={APS}
}

@article{bahouri2022global,
	title={Global well-posedness for the derivative nonlinear Schr{\"o}dinger equation},
	author={Bahouri, Hajer and Perelman, Galina},
	journal={Invent. Math.},
	volume={229},
	number={2},
	pages={639--688},
	year={2022},
	publisher={Springer}
}

@article{colliander2001global,
	title={Global well-posedness for Schr{\"o}dinger equations with derivative},
	author={Colliander, James and Keel, Markus and Staffilani, Gigliola and Takaoka, Hideo and Tao, Terence},
	journal={SIAM J. Math. Anal.},
	volume={33},
	number={3},
	pages={649--669},
	year={2001},
	publisher={SIAM}
}

@article{li2018numerical,
	author = {Li, Shu-Cun and Li, Xiang-Gui and Shi, Fang-Yuan},
	year = {2018},
	month = {03},
	pages = {239-249},
	title = {Numerical Methods for the Derivative Nonlinear Schrödinger Equation},
	volume = {19},
	journal = {Int. J. Nonlinear Sci. Numer. Simul.},
	doi = {10.1515/ijnsns-2016-0184}
}

@article{hayashi1992derivative,
	title={On the derivative nonlinear Schr{\"o}dinger equation},
	author={Hayashi, Nakao and Ozawa, Tohru},
	journal={Phys. D},
	volume={55},
	number={1-2},
	pages={14--36},
	year={1992},
	publisher={Elsevier}
}

@article{takaoka1999well,
	title   = {Well-posedness for the one-dimensional nonlinear Schr{\"o}dinger equation with the derivative nonlinearity},
	author  = {Takaoka, Hideo},
	journal = {Adv. Differential Equations},
	volume  = {4},
	number  = {4},
	pages   = {561--580},
	year    = {1999},
	doi     = {10.57262/ade/1366031032}
}

@article{colliander2002refined,
	title={A refined global well-posedness result for Schr{\"o}dinger equations with derivative},
	author={Colliander, James and Keel, Markus and Staffilani, Gigliola and Takaoka, Hideo and Tao, Terence},
	journal={SIAM J. Math. Anal.},
	volume={34},
	number={1},
	pages={64--86},
	year={2002},
	publisher={SIAM}
}

@article{wu2015global,
	title={Global well-posedness on the derivative nonlinear Schr{\"o}dinger equation},
	author={Wu, Yifei},
	journal={Anal. PDE},
	volume={8},
	number={5},
	pages={1101--1112},
	year={2015},
	publisher={Mathematical Sciences Publishers}
}

@article{herr2006cauchy,
	title={On the Cauchy problem for the derivative nonlinear Schr{\"o}dinger equation with periodic boundary condition},
	author={Herr, Sebastian},
	journal={Int. Math. Res. Not.},
	volume={2006},
	number={9},
	pages={96763--96763},
	year={2006},
	publisher={OUP}
}

@article{bahouri2024global,
	title={Global well-posedness for the derivative nonlinear Schr{\"o}dinger equation with periodic boundary condition},
	author={Bahouri, Hajer and Perelman, Galina},
	journal={Int. Math. Res. Not. IMRN},
	volume={2024},
	number={24},
	pages={14479--14518},
	year={2024},
	publisher={Oxford University Press}
}

@article{biagioni2001ill,
	title={Ill-posedness for the derivative Schr{\"o}dinger and generalized Benjamin-Ono equations},
	author={Biagioni, Hebe A. and Linares, Felipe},
	journal={Trans. Amer. Math. Soc.},
	volume={353},
	number={9},
	pages={3649--3659},
	year={2001}
}

@article{ma1999inverse,
	title={On inverse recursion operator and tri-Hamiltonian formulation for a Kaup-Newell system of DNLS equations},
	author={Ma, Wen-Xiu and Zhou, Ruguang},
	journal={J. Phys. A},
	volume={32},
	number={20},
	pages={L239--L242},
	year={1999}
}

@article{willox1995complete,
	title={Complete integrability of a modified vector derivative nonlinear Schr{\"o}dinger equation},
	author={Willox, Ralph and Hereman, Willy and Verheest, Frank},
	journal={Phys. Scripta},
	volume={52},
	number={1},
	pages={21--26},
	year={1995}
}

@article{li2017high,
	title={High-order numerical method for the derivative nonlinear Schr{\"o}dinger equation},
	author={Li, Shu-Cun and Li, Xiang-Gui and Cao, Jun-Jie and Li, Wen-Bo},
	journal={Int. J. Model. Simul. Sci. Comput.},
	volume={8},
	number={01},
	pages={1750017},
	year={2017},
	publisher={World Scientific}
}

@article{he2024partial,
	title={A partial-integrable numerical simulation scheme of the derivative nonlinear Schr{\"o}dinger equation},
	author={He, Tingxiao and Wang, Yun and Zhang, Yingnan},
	journal={Math. Comput. Simulation},
	volume={220},
	pages={630--639},
	year={2024},
	publisher={Elsevier}
}

@article{cui2024numerical,
	title={Numerical inverse scattering transform for the derivative nonlinear Schr{\"o}dinger equation},
	author={Cui, Shikun and Wang, Zhen},
	journal={Nonlinearity},
	volume={37},
	number={10},
	pages={105015},
	year={2024},
	publisher={IOP Publishing}
}

@article{VougiantzisZouraris2026,
	author  = {Vougiantzis, Nikolaos and Zouraris, Georgios E.},
	title   = {On the convergence of a conservative {Crank--Nicolson}
	finite difference method for the derivative nonlinear
	{Schr{\"o}dinger} equation},
	journal = {Discrete and Continuous Dynamical Systems - B},
	volume  = {39},
	pages   = {64--98},
	year    = {2026},
	doi     = {10.3934/dcdsb.2026083}
}

@misc{ji2026low,
	title={A low regularity exponential-type integrator for the derivative nonlinear Schr{\"o}dinger equation},
	author={Ji, Lun and Li, Hang and Ostermann, Alexander},
	note={Preprint, arXiv:2601.20212},
	year={2026}
}

@misc{JiLiOstermannZhong2026,
	author  = {Ji, Lun and Li, Hang and Ostermann, Alexander and Zhong, Gangfan},
	title   = {Explicit {Fourier} integrator for the periodic {dNLS}
	via gauge transformation: Low-regularity estimates in
	discrete {Bourgain} spaces},
	note = {Preprint, arXiv:2606.19648},
	year    = {2026},
}

@misc{WuYangJiang2026,
	author  = {Wu, Liping and Yang, Li and Jiang, Chaolong},
	title   = {High-order multi-structures-preserving exponential
	integrators for the derivative nonlinear
	{Schr\"odinger} equation},
	note = {Preprint, arXiv:2606.11734},
	year    = {2026},
}

@article{hayashi2019long,
	title={Long-period limit of exact periodic traveling wave solutions for the derivative nonlinear Schr{\"o}dinger equation},
	author={Hayashi, Masayuki},
	journal={Ann. Inst. H. Poincar{\'e} Anal. Non Lin{\'e}aire},
	volume={36},
	number={5},
	pages={1331--1360},
	year={2019}
}

@book{MarsdenRatiu1999,
	title     = {Introduction to Mechanics and Symmetry: A Basic Exposition of Classical Mechanical Systems},
	author    = {Marsden, Jerrold E. and Ratiu, Tudor S.},
	series    = {Texts in Applied Mathematics},
	volume    = {17},
	edition   = {2},
	publisher = {Springer},
	address   = {New York, NY},
	year      = {1999},
}

@book{poisson,
	title     = {Poisson Structures},
	author    = {Laurent-Gengoux, Camille and Pichereau, Anne and Vanhaecke, Pol},
	series    = {Grundlehren der mathematischen Wissenschaften},
	volume    = {347},
	publisher = {Springer},
	address   = {Berlin, Heidelberg},
	year      = {2013},
}

@book{shenjie,
	title     = {Spectral Methods: Algorithms, Analysis and Applications},
	author    = {Shen, Jie and Tang, Tao and Wang, Li-Lian},
	series    = {Springer Series in Computational Mathematics},
	volume    = {41},
	edition   = {1},
	publisher = {Springer},
	address   = {Berlin, Heidelberg},
	year      = {2011},
}

@Article{BHL,
	title =	 {High-Order Mass- and Energy-Conserving Methods for the Nonlinear Schr\"{o}dinger Equation},
	author =	 {Bai, Genming and Hu, Jiashun and Li, Buyang},
	journal =	 {SIAM J. Sci. Comput.},
	volume =	 46,
	year =	 2024,
	pages =	 {A1026-A1046},
}

@Article{Bai1,
	title =	 {Multi-symplectic runge–kutta–nystr\"{o}m methods for nonsmooth
	nonlinear schr\"{o}dinger equations},
	author =	 {Bai, Jiejing},
	journal =	 {J. Math. Anal. Appl.},
	volume =	 444,
	year =	 2016,
	pages =	 {721–736},
}

@Article{Bai2,
	title =	 {Weak multi-symplectic reformulation and geometric
	numerical integration for the nonlinear schr\"{o}dinger equations with delta potentials},
	author =	 {Bai, Jiejing and Li, Chun and Liu, Xiao-Yan},
	journal =	 {IMA J. Numer. Anal.},
	volume =	 38,
	year =	 2018,
	pages =	 {399–429},
}

@Article{BUL,
	title =	 {Energy-preserving methods for non-smooth nonlinear Schr\"{o}dinger equations},
	author =	 {Bai, Jiejing and Ullah, Hassan and Li, Chun},
	journal =	 {Appl. Numer. Math.},
	volume =	 185,
	year =	 2023,
	pages =	 {188-202},
}

@Article{Bao1,
	title =	 {Uniform error estimates of finite difference methods for the nonlinear Schr\"{o}dinger
	equation with wave operator},
	author =	 {Bao, Weizhu and Cai, Yongyong},
	journal =	 {SIAM J. Numer. Anal.},
	volume =	 50,
	year =	 2012,
	pages =	 {492-521},
}

@Article{Bao2,
	title =	 {Optimal error bounds on the exponential wave integrator for the nonlinear Schr\"{o}dinger equation with low regularity potential and nonlinearity},
	author =	 {Bao, Weizhu and Wang, Chushan},
	journal =	 {SIAM J. Numer. Anal.},
	volume =	 62,
	year =	 2024,
	pages =	 {93-118},
}

@Article{Gau,
	title =	 {Numerical long-time energy conservation for the nonlinear Schr\"{o}dinger equation},
	author =	 {Gauckler, Ludwig},
	journal =	 {IMA J. Numer. Anal.},
	volume =	 37,
	year =	 2017,
	pages =	 {2067-2090},
}

@Article{HLL,
	title =	 {Multi-symplectic runge–kutta–nystr\"{o}m methods
	for nonlinear Schr\"{o}dinger equations with variable coefficients},
	author =	 {Hong, Jialin and Liu, Xiao-Yan and Li, Chun},
	journal =	 {J. Comput. Phys.},
	volume =	 226,
	year =	 2007,
	pages =	 {1968-1984},
}

@article{Barletti2024,
	title = {Recent advances in the numerical solution of the Nonlinear Schrödinger Equation},
	journal = {J. Comput. Appl. Math.},
	volume = {445},
	pages = {115826},
	year = {2024},
	author = {Barletti, Luigi and Brugnano, Luigi and Gurioli, Gianmarco and Iavernaro, Felice},
}

@article{CaoLiLin2024,
	title={A new second-order low-regularity integrator for the cubic nonlinear Schr{\"o}dinger equation},
	author={Cao, Jiachuan and Li, Buyang and Lin, Yanping},
	journal={IMA J. Numer. Anal.},
	volume={44},
	number={3},
	pages={1313--1345},
	year={2024},
	publisher={Oxford University Press},
}

@article{ostermann2018,
	author  = {Ostermann, Alexander and Schratz, Katharina},
	title   = {Low regularity exponential-type integrators for semilinear
	{Schr{\"o}dinger} equations},
	journal = {Found. Comput. Math.},
	volume  = {18},
	year    = {2018},
	pages   = {731--755},
	doi     = {10.1007/s10208-017-9352-1}
}

@article{HoldenKarlsenRisebroTao2011,
	author  = {Holden, Helge and Karlsen, Kenneth H. and Risebro, Nils Henrik and Tao, Terence},
	title   = {Operator splitting for the {KdV} equation},
	journal = {Math. Comp.},
	volume  = {80},
	number  = {274},
	year    = {2011},
	pages   = {821--846},
	doi     = {10.1090/S0025-5718-2010-02402-0}
}

@article{HochbruckOstermann2010,
  author = {Hochbruck, Marlis and Ostermann, Alexander},
  title = {Exponential integrators},
  journal = {Acta Numer.},
  volume = {19},
  pages = {209--286},
  year = {2010},
  doi = {10.1017/S0962492910000048}
}

@article{GaucklerLubich2010,
  author = {Gauckler, Ludwig and Lubich, Christian},
  title = {Nonlinear {Schr{\"o}dinger} equations and their spectral semi-discretizations over long times},
  journal = {Found. Comput. Math.},
  volume = {10},
  pages = {141--169},
  year = {2010},
  doi = {10.1007/s10208-010-9059-z}
}

\end{document}